\documentclass[10pt,a4paper,reqno]{amsart}
\usepackage[margin=3cm]{geometry}

\usepackage[T1]{fontenc}
\usepackage{amssymb,url,xspace,amsthm,adjustbox}%, stix}
\usepackage{imakeidx}
\makeindex[columns=2]

\usepackage[alphabetic,nobysame]{amsrefs}
\usepackage{mathtools}
\usepackage{graphicx}
\usepackage{pgfplots}
\usepackage{mathdots}
\pgfplotsset{compat=1.18}

\newcommand{\bspm}{\left(\begin{smallmatrix}}
\newcommand{\espm}{\end{smallmatrix}\right)}

\newcommand{\Rep}{\operatorname{\mathbf{Rep}}}

\newcommand{\ur}{\operatorname{ur}}

\newcommand{\ZZ}{{\mathbb{Z}}}
\newcommand{\NN}{{\mathbb{N}}}
\newcommand{\CC}{{\mathbb{C}}}

\newcommand{\QQ}{{\mathbb{Q}}}

\newcommand{\RR}{{\mathbb{R}}}

\DeclareMathOperator{\GL}{GL}

\DeclareMathOperator{\SL}{SL}

\DeclareMathOperator{\Sp}{Sp}

\DeclareMathOperator{\SO}{SO}

\newcommand{\Lgroup}[1]{{\hskip-2 pt \,^L\hskip-1pt{#1}}}
\newcommand{\dualgroup}[1]{{\widehat{#1}}}

\DeclareMathOperator{\Gal}{Gal}
\newcommand{\Frob}{{\operatorname{Fr}}}

\DeclareMathOperator{\Ad}{Ad}

\newcommand{\abs}[1]{{\vert #1 \vert}}
\newcommand{\ceq}{{\, :=\, }}
\newcommand{\tq}{{\ \vert\ }}
\newcommand{\iso}{{\ \cong\ }}

\DeclareMathOperator{\diag}{diag}

\makeatletter
\newcommand{\labitem}[2]{
\def\@itemlabel{\textbf{#1}}
\item
\def\@currentlabel{#1}\label{#2}}
\makeatother
\newcommand{\Res}{\operatorname{Res}}

\newcommand{\Aut}{\mathrm{Aut}}

\newcommand{\Int}{\text{Int}}

\newcommand{\Hom}{\mathrm{Hom}}

 \newcommand{\BC}{{\mathbb {C}}}

\newcommand{\ABV}{{\mbox{\raisebox{1pt}{\scalebox{0.5}{$\mathrm{ABV}$}}}}}

\newcommand{\bpm}{\begin{pmatrix}}
\newcommand{\epm}{\end{pmatrix}}

\usepackage{float}

\usepackage{quiver}

\usepackage{datetime}
\usepackage[T1]{fontenc}
\usepackage{amssymb}
\usepackage{mathrsfs,stmaryrd}
\usepackage{yfonts, bbm}
\usepackage{enumitem}
\usepackage{hyperref}
\hypersetup{
  colorlinks   = true, %Colours links instead of ugly boxes
  urlcolor     = red, %Colour for external hyperlinks
  linkcolor    = blue, %Colour of internal links
  citecolor   = green %Colour of citations
}

\usepackage{tikz}
\usetikzlibrary{shapes,arrows,calc,matrix}
\usepackage{tikz-cd}
\usepackage{todonotes}
\usepackage{color}

\theoremstyle{definition}

\newtheorem{theorem}{Theorem}[section]
\newtheorem{corollary}[theorem]{Corollary}
\newtheorem{lemma}[theorem]{Lemma}
\newtheorem{proposition}[theorem]{Proposition}

\newtheorem{definition}[theorem]{Definition}
\newtheorem{remark}[theorem]{Remark}
\newtheorem{example}[theorem]{Example}

\newcommand{\im}{\operatorname{im}}

\date{\today}     

\title[Arthur Packets, Harder-Narasimhan Filtrations]{Arthur Packets, Harder-Narasimhan Filtrations, and Quantum Circuit Synthesis}

\author[C.L.R. Cunningham]{Clifton L.R. Cunningham}
\address{Department of Mathematics and Statistics, University of Calgary, 
2500 University Drive NW, 
Calgary, Alberta, 
T2N 1N4, 
Canada}
\email{ccunning@ucalgary.ca}

\thanks{This work was supported by the National Research Council (NRC) through the Applied Quantum Computing (AQC) challenge program.}

\author[A.A.A. Mahmoud]{Ali A.A. Mahmoud}
\address{National Research Council Canada
1200 Montreal Road, Building M-58
Ottawa, ON K1A 0R6, Canada}
\email{Ali.Mahmoud@nrc-cnrc.gc.ca}

\thanks{}

\author[J. Steele]{James Steele}
 \address{Department of Mathematics and Statistics, University of Calgary, 
 2500 University Drive NW, 
 Calgary, Alberta, 
 T2N 1N4, 
 Canada}
\email{james.steele@ucalgary.ca}

\thanks{}

\begin{document}

\begin{abstract}
This paper applies new geometric results in the local Langlands program to two problems in quantum computing.
For this application, we prove the Closure-Order Conjecture for all pure classical groups and we extend the scope of bounds on the failure or temperedness of local components of automorphic representations required for circuit synthesis in current and proposed models of quantum computing.
\end{abstract}
 
\maketitle

\tableofcontents

\section{Introduction}

The geometry developed in this paper connects two related problems in quantum computing. 
The first is the construction of \emph{golden gate sets}: instruction sets for quantum computers that are provably as efficient as possible. 
The second is \emph{exact circuit synthesis}: given an operation that a quantum computer can perform perfectly, find the shortest sequence of instructions that performs it. 
These two problems are studied by different communities with different tools, but, as we will see, both are governed by a convexity order on the stack on Langlands parameters called the Langlands Exponents (LE) order, explained in Section~\ref{sec:GG-exponent-lists}.

On the number-theoretic side of the first problem, the Langlands Exponents order controls how far a local Langlands parameter is from
being ``tempered'', a notion explained below. On the algorithmic side of the second problem, the order compares circuits by cost: each local Langlands parameter is assigned a vector recording the powers of a fixed prime needed to clear the denominators of its entries - a quantity that, in the simplest case, tracks the number of expensive non-Clifford T-gates - and the Langlands Exponents order is exactly the order in which these vectors are compared. Our main comparison theorem
 relates this order to the geometry of Vogan varieties.

\subsection{Golden gate sets and the Ramanujan property}
\label{ssec:goldenGatesBackground}
 
A quantum computer acting on $b$ qubits performs operations that are
unitary matrices of size $2^b \times 2^b$; that is, elements of the
group $U(2^b)$. The machine cannot perform arbitrary unitaries
directly. Instead it has a small fixed set $S$ of basic operations,
called gates, and every computation must be written as a product ---
a ``word'' --- in these gates. Since an overall phase factor has no
physical meaning, the group that actually matters is the projective
unitary group $PU(n)$ (here $n = 2^b$), in which two unitaries
differing by a scalar are considered equal.
 
The basic problem of quantum compiling is then: given the gate set
$S$ and a target operation $u \in PU(n)$, find a short word in $S$
whose product lies within distance $\varepsilon$ of $u$. There is a
hard lower limit on how short such words can be. There are $|S|^\ell$ Words of length $\ell$, while covering $PU(n)$ to accuracy $\varepsilon$ requires roughly $(1/\varepsilon)^{\dim PU(n)}$
distinct points; comparing the two counts shows that some targets
need words of length at least about
$\log_{|S|}\!\big(1/\varepsilon^{\dim PU(n)}\big)$. The
general-purpose Solovay--Kitaev algorithm, which works for any gate
set, produces words of length $O(\log^c(1/\varepsilon))$ with an
exponent $c$ close to $4$ --- polynomially longer than the limit.
Following Sarnak \cite{Sar15}, a gate set is called \emph{golden}
when it meets the counting limit (up to lower-order terms), and
\emph{super-golden} when, in addition, there is a fast algorithm ---
a \emph{navigation} algorithm --- that actually finds words within a
constant factor of the shortest.
 
All known golden gate sets come from number theory. The prototype is
the work of Parzanchevski and Sarnak \cite{PS18} for $PU(2)$, the
single-qubit case. Their gates generate a group of matrices whose
entries are fractions with only a fixed prime $p$ in the denominator;
such a group acts naturally on a $p$-adic object called a
Bruhat--Tits tree (an infinite regular tree), and this action is what
makes both the optimality proof and the navigation algorithm work.
Evra and Parzanchevski \cite{EP22} carried out the analogous
construction for $PU(3)$, and Dalal, Evra, and Parzanchevski
\cite{DEP25} recently extended it to the multi-qubit groups $PU(4)$ and
$PU(2^b)$. The essential analytic input for these higher cases is
the endoscopic classification of automorphic representations of unitary groups, due to Mok \cite{Mok15}.

At the heart of this work is a theorem on certain instances of endoscopic transfer, or Kottwitz-Shelstad transfer as it is also known. 
New work \cite{CHLLRXS26} gives a fully geometric and local description of Kottwitz-Shelstad transfer in great generality, including the instances needed for the key inputs from \cite{Mok15} for the two problems in quantum computing that concern us.

\subsection{Benchmarking temperedness}

In its modern form, the Ramanujan Conjecture concerns automorphic representations. 
For a reductive group $G$ over a number field $F$, an automorphic representation $\pi$ is a representation of $G(\mathbb{A}_F)$ appearing in the complex Hilbert space $L^2(G(F)\backslash G(\mathbb{A}_{F}))$, where $\mathbb{A}_{F}$ is the ring of adeles for $F$.
Every maximal ideal $\mathfrak{p}$ in the ring $\mathcal{O}_F$ of integers of $F$ determines a $p$-adic field $F_\mathfrak{p}$ and a complex representation $\pi_\mathfrak{p}$ of $G(F_\mathfrak{p})$.
Bounds on the asymptotic behaviour of the matrix coefficients of $\pi_\mathfrak{p}$ play an important role in our application to quantum computation.
We refer to the infimum $t(\pi_\mathfrak{p})$ of all $0 < t < 1$ such that the matrix coefficients for $\pi_\mathfrak{p}$ lie in $L^{2/(1-t)}(G(F_\mathfrak{p}))$ as the {\it temperedness of $\pi_\mathfrak{p}$}\index{$t(\pi_\mathfrak{p})$, temperedness of $\pi_\mathfrak{p}$}.
Note that $t(\pi_\mathfrak{p}) =0$ means exactly that the representation $\pi_\mathfrak{p}$ is tempered and positive values of $t$ record failure of temperedness.
The Ramanujan Conjecture predicts that if $G$ is connected and quasisplit and if $\pi$ is globally generic and cuspidal, then $t(\pi_\mathfrak{p})=0$ for every $\mathfrak{p}$.

Automorphic representations $\pi$ for which $\pi_\mathfrak{p}$ is not tempered, for some prime $\mathfrak{p}$, appear naturally many contexts, including the problem of finding gates for quantum computation, where $t(\pi_\mathfrak{p})$ plays an important role in analytic estimates appearing in circuit synthesis.
This paper uses new results on local Arthur packets to control the temperedness of such $\pi_\mathfrak{p}$.

To control $t(\pi_\mathfrak{p})$ we benchmark its value using local Arthur packets. 
Local Arthur packets are finite (multi)sets $\Pi_{\psi_\mathfrak{p}}(G)$ of representations of $G(F_\mathfrak{p})$ indexed by an Arthur parameter $\psi_\mathfrak{p} : W''_{F_\mathfrak{p}} \to \Lgroup{G}$; they are defined in \cites{arthur2013endoscopic,Mok15} for quasisplit classical groups using the endoscopic classification of Arthur-type representations of $G(F_\mathfrak{p})$.
Since Arthur's work, the same strategy has been used to find local Arthur packets for pure inner forms of quasisplit classical groups.
A general definition of local Arthur packets for $G$ 
%that includes a class of disconnected groups
is proposed in \cite{CHLLRXS26} where it is also shown to be consistent with the cases above; in fact, the general definition is consistent with all previously known instances of local Arthur packets.

\subsection{Orbit-Closure Conjecture}

In the applications mentioned above, $\pi_\mathfrak{p}$ comes equipped with an Arthur parameter $\psi_\mathfrak{p}$ such that 
$\pi_\mathfrak{p}$ is contained in the Arthur packet $\Pi_{\psi_\mathfrak{p}}(G)$.
This is the first step in the benchmarking mentioned above. 
The second is provided by the {\it Orbit-Closure Conjecture}\index{Orbit-Closure Conjecture} \cite{Xu24}*{Conjecture 3.1} which predicts
\[
\pi_\mathfrak{p} \in \Pi_{\psi_\mathfrak{p}}(G)
\qquad\implies\qquad
\phi_{\pi_\mathfrak{p}} \geq_{\textrm{ZC}} \phi_{\psi_\mathfrak{p}}.
\]
The Zariski-closure order on Langlands parameters \cite{CHLLRXS26}*{Definition~10.7} is defined by identifying Langlands parameters with points in a family of varieties, called Vogan varieties, indexed by the stable Bernstein centre, with an action of the dual group $\dualgroup{G}$, then comparing the Zariski-closure of the orbits of these points.

The Orbit-Closure Conjecture was proved in \cite{HLLZ25} for symplectic and split odd special orthogonal groups.
In this paper we are especially interested in the case when $G$ is a unitary group, which does not fall into these known cases, so we include a proof here that includes these groups and many others.
Because this conjecture is a trivial consequence of \cite{CHLLRXS26} (which was not available when \cite{HLLZ25} was written) in great generality, we include the proof here.

Before stating the Orbit-Closure Conjecture we must precisely address two questions: (1) what are the groups $G$ that we consider in this paper, and (2) what is the definition of an Arthur packet for these groups?

%\begin{enumerate}
%\item[(1)]    
\noindent
(1) In Theorem~\ref{theorem: OCC}, below, $G$ is any reductive group over a $p$-adic field $F_\mathfrak{p}$ which is pure to its quasisplit form $G^*$ and such that the component group of $G^*$ is trivial or of prime order generated by an outer automorphism $\theta$ of the identity component that fixes a pinning over $F_\mathfrak{p}$. 
These are the groups considered in \cite{CHLLRXS26}; see especially \cite{CHLLRXS26}*{Section~3}.
This class of groups includes all unitary groups $\mathrm{U}_n^{E,H}$ over $F_\mathfrak{p}$ and also $\mathrm{SU}_n^{E,H}$ and $\mathrm{PU}_n^{E,H}$ and many groups that are not classical, such as $G_2$ and $E_8$.
The case when $G^*$ is classical is discussed in Section~\ref{sec:classical}, including the outer automorphism $\theta \in \Aut_{F_\mathfrak{p}}((G^*)^0)$ and the Arthur parameters for $G$; in this case we refer to $G$ as a {\it pure classical group}\index{pure classical group}.
It should be noted that we consider $\mathrm{O}^\alpha_{2n}$ to be classical but not $\mathrm{SO}^\alpha_{2n}$, for reasons that are explained in Section~\ref{sec:classical}.
%\item[(2)] 

\noindent
(2) For pure classical groups $G$ over $F_\mathfrak{p}$, \cite{CHLLRXS26}*{Theorem~1.1} shows that Arthur packets are ABV-packets; this is called Vogan's Conjecture on local Arthur packets.
It follows from this result that, for the more general class of algebraic groups $G$ above, Arthur packets should be defined as ABV-packets for Langlands parameters of Arthur type. 
%The rationale for this principle is discussed in \cite{CHLLRXS26}*{Introduction}.
Sicne ABV-packets are characterized geometrically, this result on Arthur packets connects to the geometry used in this paper for quantum computation. 
%\end{enumerate}

\begin{theorem}[Orbit-Closure Conjecture, \cite{Xu24}*{Conjecture 3.1}]
\label{theorem: OCC}
Let $G$ be a reductive group over $F_\mathfrak{p}$ which is pure to its quasisplit form $G^*$ and suppose $G^*$ has a trivial or prime-order component group generated by an outer automorphism of the identity component that fixes a pinning.
Let $\psi_\mathfrak{p}$ be an Arthur parameter for $G$ and let $\phi_{\psi_\mathfrak{p}}$ be its Langlands parameter.
Then
\[
\pi_\mathfrak{p} \in \Pi_{\psi_\mathfrak{p}}(G)
\qquad\implies\qquad
\phi_{\pi_\mathfrak{p}} \geq_{\textrm{ZC}} \phi_{\psi_\mathfrak{p}},
\]
where $\phi_{\pi_\mathfrak{p}}$ is the Langlands parameter for $\pi_\mathfrak{p}$.
In other words, the Langlands parameter for every representation in the Arthur packet $\Pi_{\psi_\mathfrak{p}}(G)$ dominates the Langlands parameter for $\psi_\mathfrak{p}$, in the Zariski-closure order.
\end{theorem}

\begin{proof}
By \cite{CHLLRXS26}*{Theorem~1.1}, the Arthur packet $\Pi_{\psi_\mathfrak{p}}(G)$ is an ABV-packet:
$
\Pi_{\psi_\mathfrak{p}}(G)
=
\Pi^\ABV_{\phi_{\psi_\mathfrak{p}}}(G).
$
It now follows from \cite{CHLLRXS26}*{Corollary~B.5} that if $\pi_\mathfrak{p} \in \Pi^\ABV_{\phi_{\psi_\mathfrak{p}}}(G)$ then $C_{\phi_{\psi_\mathfrak{p}}} \subset \overline{C_{\phi_{\pi_\mathfrak{p}}}}$ which, following \cite{CHLLRXS26}*{Definition~10.7}, expresses the Zariski-closure order on the Langlands parameters: $\phi_{\psi_\mathfrak{p}} \leq_{\mathrm{ZC}} \phi_{\pi_\mathfrak{p}}$.
\end{proof}

The Zariski-closure order suggests a heuristic that we explore in this paper: if $\pi_\mathfrak{p} \in \Pi_{\psi_\mathfrak{p}}(G)$ then $\pi_\mathfrak{p}$ is at least as tempered as all the representations in the L-packet $\Pi_{\phi_{\psi_\mathfrak{p}}}(G)$.
This is reasonable since representations that are maximal in the Zariski-closure order are tempered.
However, this heuristic is too imprecise to be useful.
To benchmark temperedness itself, we must consider other orders on Langlands parameters and, by proxy, irreducible representations. 

\subsection{Langlands exponents and the main result}

In order to benchmark temperedness, in Section~\ref{sec:GG-exponent-lists} we specialize the Langlands classification for parameters given in \cite{CHLLRXS26}*{Section~5} to the case of pure classical groups $G$.
This allows us to attach an explicit combinatorial device, called the {\it Langlands exponent list, $L_\phi$}\index{$L_\phi$, the Langlands exponents list for $\phi$} to any Langlands parameter $\phi$ for a pure classical group $G$.
As explained in Section~\ref{sec:GG-exponent-lists}, Langlands exponent lists admit a natural partial order defined by partial sums $\sigma_i(L_\phi)$ and in Definition~\ref{def:GG-order} we use this to define the \emph{Langlands exponents order} on Langlands parameters for pure classical groups $G$:
\[
\phi_1\leq_{\mathrm{LE}} \phi_2 
\qquad\iff\qquad
\sigma_i(L_{\phi_1}) \leq \sigma_i(L_{\phi_2}),\ \forall i.
%\quad\iff\quad L_{\phi_1}\leq_\mathrm{LE} L_{\phi_2}.
\]
As we show in this paper, the Langlands exponents order is \emph{not} the same as the Zariski-closure order.

In the case of unitary groups $G = \mathrm{U}_n^{E,H}$, the Langlands exponents order appears in \cite{DEP25}*{Section~6.1} and it is related to temperedness $t(\pi_\mathfrak{p})$ by \cite{DEP25}*{Corollary~6.2.3}:
\begin{equation}\label{equation: tL}
t(\pi_\mathfrak{p}) \leq \mathop{\mathrm{max}}\limits_{1\leq k \leq {\lfloor\frac{n}{2}\rfloor}}
\frac{2 \sigma_k(L_{\phi_{\pi_\mathfrak{p}}})}{k(n-k)}.
\end{equation}
In this way we see that the temperedness of $\pi_\mathfrak{p}$ is controlled by the Langlands exponents $L_{\phi_{\pi_\mathfrak{p}}}$ of the Langlands parameter $\phi_{\pi_\mathfrak{p}}$ of $\pi_\mathfrak{p}$.
In fact, the proof of \cite{DEP25}*{Corollary~6.2.3} adapts to any pure classical group using results from \cite{CHLLRXS26}, but we do not pursue that here.

This leads naturally to \cite{DEP25}*{Conjecture~6.3.4}, which predicts that benchmarking $\pi_\mathfrak{p}$ in an Arthur packet $\Pi_{\psi_\mathfrak{p}}(G)$ would give control over the associated Langlands exponents, which by \eqref{equation: tL} would give direct control over the temperedness of $\pi_\mathfrak{p}$.
For $G=\Sp_{2n}$ and split $\SO_{2n+1}$, \cite{DEP25}*{Conjecture~6.3.4} is proved in \cite{HLLZ25}*{Corollary~5.10(2)}.
In this paper we show that this is true for all pure classical groups.

\begin{theorem}[Theorem~\ref{thm:closure-GG}, \cite{DEP25}*{Conjecture~6.3.4}]
\label{theorem: LEO}
    Let $G$ be a pure classical group and let $\psi_\mathfrak{p}$ be an Arthur parameter for $G$.
    Then
    \[
    \pi_\mathfrak{p} \in \Pi_{\psi_\mathfrak{p}}(G)
    \qquad\implies\qquad
    \phi_{\pi_\mathfrak{p}} \leq_{\mathrm{LE}} \phi_{\psi_\mathfrak{p}}.
    \]
    The Langlands parameter for every representation in $\Pi_{\psi_\mathfrak{p}}(G)$ is dominated by the Langlands parameter $\phi_\psi$, in the Langlands exponents order.
\end{theorem}

\subsection{Harder-Narasimhan order and the proof of the main result}

Our proof of Theorem~\ref{theorem: LEO} for pure classical groups uses yet another order on Langlands parameters, called the Harder-Narasimhan order. This order is obtained by observing that Vogan varieties for pure classical groups are quiver representation varieties, and further that these quiver representation varieties arise as the fix by a semisimple automorphism acting on a Vogan variety, also a quiver representation variety, for a general linear group. 
This observation means that every Langlands parameter $\phi$ defines a representation $M_\phi$ of a quiver.
Quiver representations carry a filtration, called the Harder-Narasimhan filtration, that can be used to define and order on these representations, which in turn gives an order on Langlands parameters by this chain of identifications.

Next, we prove that benchmarking $\pi_\mathfrak{p}$ in $\Pi_{\psi_\mathfrak{p}}(G)$ bounds the Langlands parameter in this order, as follows.

\begin{theorem}[Theorem~\ref{thm:closure-GG}]
\label{theorem: HN-closure}
Let $G$ be a pure classical group over $F_\mathfrak{p}$.
Let $\psi_\mathfrak{p}$ be an Arthur parameter for $G$ and let $\phi_\psi$ be the Langlands parameter determined by $\psi$.
\[
\pi_\mathfrak{p} \in \Pi_{\psi_\mathfrak{p}}(G)
\qquad\implies\qquad
{\phi_\pi} \leq_{\mathrm{HN}} {\phi_\psi}.
\]
Thus, the Langlands parameter for every representation in $\Pi_{\psi_\mathfrak{p}}(G)$ is dominated by the Langlands parameter $\phi_\psi$, in the Harder-Narasimhan order.
\end{theorem}

We have now seen three orders on Langlands parameters: the Zariski-closure order, the Langlands exponents order and the Harder-Narasimhan order. 
We show that the Langlands exponents order coincides with the Harder-Narasimhan order for Langlands parameters with unramified infinitesimal parameters.

\begin{theorem}[Theorem~\ref{thm:GG-convexity}]
    Let $G$ be a pure classical group over a $p$-adic field $F_\mathfrak{p}$ and let $\phi_1$ and $\phi_2$ be Langlands parameters for $G$ with unramified infinitesimal parameters. Then
    \[
    \phi_1 \leq_{\mathrm{LE}} \phi_2 
    \qquad\iff\qquad
    \phi_1 \leq_{\mathrm{HN}} \phi_2
    \]
\end{theorem}

Combining Theorem~\ref{thm:GG-convexity} with Theorem~\ref{theorem: HN-closure} concludes the proof of Theorem~\ref{theorem: LEO}, which is the main mathematical result of this paper.

In Section~\ref{ssec:exactSynthesis} we return to the problem of exact synthesis and make some remarks on further applications of the main mathematical result.

%\subsection{Relation to other work} In \cite{HLLZ25} three other orders on Langlands parameters are discussed: the Deligne partition order, the Arthur partition order and the operator order. The Harder-Narasimhan order is distinct from each of these, as we show in Section~\ref{appendix:orders}.
%Our motivation for this paper comes from quantum circuit design.
%We observe that the arguments before \cite{DEP25}*{Conjecture~6.3.4} apply to all unitary groups $\mathrm{U}_n^{E,H}$ over $p$-adic fields.
%We remark that \cite{HLLZ25}*{Corollary~5.10(2)} does not prove \cite{DEP25}*{Conjecture~6.3.4} from the Orbit-Closure conjecture. contrary to \cite{DEP25}*{Remark~6.3.5}.

\subsection{Acknowledgments}

The authors thank the National Research Council (NRC) for supporting this project from its inception.
The first author thanks Aninda Sinha, for his support and leadership of Quantum Horizons Alberta, and Alexander Hazeltine and Rahul Dalal for helpful conversations. He also thanks the University of British Columbia, where this paper was finished, for hospitality and an excellent research environment.

%\noindent \textbf{AI Disclosure.}  Generative language models were used in the preparation of this manuscript to assist with copyediting, literature review, and the analysis and refinement of mathematical arguments, all of which the author has independently verified. The author takes full responsibility for the contents of the paper.

\subsection{Notation}

For the rest of this paper we work over a local field $F$ over $\QQ_p$, writing simply $F$ for the local field $F_\mathfrak{p}$ s it appeared above.
All algebraic groups are taken over $F$, unless indicated otherwise.

%\tableofcontents

\section{Langlands Exponents for Pure Classical Groups}\label{sec:classical}

In this section we describe an explicit classification of Langlands parameters for pure classical groups $G$ using the fact that $G$ is a twisted endoscopic group for a general linear group. We use this classification in Section~\ref{sec:GG-exponent-lists} to define the Langlands exponent list attached to any Langlands parameter of $G$. These lists will be a principal combinatorial device throughout this article, which we will need for both general linear groups in addition to the broader collection of algebraic groups studied in \cite{CHLLRXS26}, referred to as pure classical groups. As such, for this section only, we let $G$ be either a pure classical group or a general linear group, and we'll restrict our focus to the former in sequel. 

\subsection{Pure Classical Groups}\label{subsection: pure classical groups}

Let $G$ be a reductive algebraic group over a non-Archimedean field $F$; let $G^*$ be a quasi-split group in the inner class of $G$.
We say \emph{$G$ is pure to $G^*$} if there is a pure inner form $\delta\in \im(Z^1(F,{G^*}^0) \to Z^1(F,G^*))$ such that $G\iso G^*_\delta$; see \cite{CHLLRXS26}*{Definition 3.5} for the notion of a pure inner form for $G^*$ and note that we do not assume $G^*$ is connected.

\begin{definition}\label{definition: pure classical}
Assuming $G$ is pure to $G^*$, we say that $G$ is a \emph{pure classical group} if 
$G^*$ has trivial or prime order component group and, for $G^+ \ceq \Res_{E/F}\GL_{N/E} \rtimes \langle\theta_N\rangle$ with $[E:F]\leq 2$, there is homomorphism of L-groups 
\[
\xi : \Lgroup{G} \rightarrow \Lgroup{G^+}
\]
and a semisimple $s\in \dualgroup{G^+}$ such that 
\[
\dualgroup{G^0} \iso Z_{\dualgroup{G^+}}(s)^0
\]
under the isomorphism determined by $\xi$.
We also insist that post-composition of Langlands parameters $\phi \mapsto \xi\circ\phi$ induces an \emph{injection}
\[
\xi_* : \Phi(G) \to \Phi(G^+).
\]
\end{definition}

We remark that $G = \GL_N$ is a pure classical group, following this definition.
Table~\ref{table: pure classical} records the data that enumerates pure classical groups. 
More detail regarding pure classical groups may be found in \cite{CHLLRXS26}*{Section~17.3}.
We remark again that pure classical groups fit into the class of groups considered in \cite{CHLLRXS26}*{Section~3}, but the class considered there includes many other groups, including but not limited to the special and projective unitary groups $\mathrm{SU}^{E}_N$ and $\mathrm{PU}^{E}_N$, spin groups and exceptional groups.

\begin{table}[ht]
\caption{Pure classical groups $G$, arranged by type, excluding the trivial case $G = G^* = G^+ = \GL_N$.
Here we use the notation $d := \abs{\im(H^1(F,{G^*}^0)\to H^1(F,G^*))}$. Full details are in Sections~\ref{example: unitary}, \ref{example: B/C} and \ref{example: D}.}
    \centering
     \renewcommand{\arraystretch}{1.2}
    \begin{tabular}{|c|c|c|c|c|}
\hline
$G$ & $G^*$ & $d$ & ${G^+}^0$ & $s\in \dualgroup{G^+}$\\
\hline
\hline
$\mathrm{U}_N^{E,H}$ & $\mathrm{U}_N^{E}$ & $2$ & $\Res_{E/F}\GL_{N/E} $ & $1\rtimes \hat\theta$\\    
$\SO^E_{2n+1}$ & $\SO_{2n+1}$ & $2$ & $\GL_{2n}$ & $1\rtimes \hat\theta$\\  
$\Sp_{2n}$ & $\Sp_{2n}$ & $1$ & $\GL_{2n+1}$ & $1\rtimes \hat\theta$\\  
$\mathrm{O}^\alpha_{2n,\delta}$ & $\mathrm{O}^\alpha_{2n}$ & $2$ & $\GL_{2n}$  & $t_{2n}\rtimes \hat\theta$\\
\hline
    \end{tabular}
    \label{table: pure classical}
\end{table}

\subsubsection{Type A}
\label{example: unitary}
Since unitary groups are important to applications of this paper, we provide more details in this case; specifically, for pure unitary groups we explicate $G$, $\Lgroup{G}$, $G^+$, $\Lgroup{G^+}$, $\xi : \Lgroup{G} \to \Lgroup{G^+}$ and $s\in \dualgroup{G^+}$ for pure unitary groups, expanding on \cite{CHLLRXS26}*{Section 17.3.1}. In this way we specify the endoscopic triple $(G^0,s,\xi^0)$ for $G^+$ for pure unitary groups $G$.
\begin{enumerate}
    \item[($G$).]
For a quadratic extension $E/F$, set $G^* = \mathrm{U}_N^{E}$; then $G^*$ is connected, quasi-split over $F$, non-split over $F$, split over $E$, and
\[
H^1(F,G^*) \iso \mathbb{Z}/2\mathbb{Z}.
\]
The non-trivial $[\delta]\in H^1(F,G^*)$ determines the non-quasisplit inner form $G^*_\delta = \mathrm{U}_N^{E,H}$.
Allowing $\delta$ to be arbitrary, set $G = G^*_\delta$. 
This group is also connected: $G^0 = G$.
\item[($\Lgroup{G}$).]
The dual group to $G$ is $\dualgroup{G} = \GL_{N/\BC}$ and the L-group is $\Lgroup{G} = \GL_{N/\BC}\rtimes W_F$,  where the action of $W_F$ on $\GL_{N/\BC}$ factors through the quotient $W_F \to W_F/W_E = \Gal(E/F) = \{ 1, c \}$ and where the non-trivial element $c \in \Gal(E/F)$ acts on $\GL_{N/\BC}$ by
%\begin{equation}\label{equation: vartheta}
\[
\vartheta_N(g) \ceq J_N\, \,^tg^{-1} J_N^{-1};
\]
%\end{equation}
here, $J_N$ is the anti-diagonal matrix with alternating signs.
\item[($G^+$).]
In this case, $G^+ = \Res_{E/F}\GL_{N/E} \rtimes\langle\theta\rangle$ for the action 
$\theta(g) \ceq J_N\, \,^tc(g)^{-1}\, J_N^{-1}$.
\item[($\Lgroup{G^+}$).]
The dual group to $G^+$ is $\dualgroup{G^+} = \GL^2_{N/\BC}\rtimes\langle{\hat\theta}\rangle$ for the action of $\langle{\hat\theta}\rangle$ on $\GL^2_{N/\BC}$ given by 
\[
{\hat\theta}(g_1,g_2) \ceq (\vartheta_N(g_2),\vartheta_N(g_1)).
\]
Now the L-group for $G^+$ is $\Lgroup{G^+} = \dualgroup{G^+}\rtimes W_F$ where the action of $W_F$ on $\langle{\hat\theta}\rangle$ is trivial and the action of $W_F$ on $\GL^2_{N/\BC}$ again factors through $\Gal(E/F)$ where the non-trivial element acts by 
\[
(g_1,g_2) \mapsto (g_2,g_1).
\]
%
%Since $W_F$ acts trivially on $\langle{\hat\theta}\rangle$ we set  $W_F^+ \ceq W_F \times {\langle{\hat\theta}\rangle}$ and write 
%\[
%\Lgroup{G^+} = \Lgroup{G^0_{\hskip-1pt N}} \rtimes %W_F^+.
%\]
%
\item[($\xi$).]
The embedding of L-groups $\xi : \Lgroup{G} \to \Lgroup{G^+}$ is given by
\[
\begin{array}{rcl}
\xi : \dualgroup{G}\rtimes W_F &\to& \dualgroup{G^+} \rtimes W_F\\
g\rtimes w &\mapsto& (g,\vartheta_N(g))\rtimes w,
\end{array}
\]
for all $g\in \dualgroup{G} = \GL_{N/\BC}$ and for all $w\in W_F$.
\item[($s$).]
Observe that, for the semisimple $s \ceq 1\rtimes{\hat\theta}\in \dualgroup{G}$, we have
\[
Z_{\dualgroup{G^+}}(s) = \dualgroup{G} \rtimes \langle{\hat\theta}\rangle,
\]
so 
\[
Z_{\dualgroup{G^+}}(s)^0 = \dualgroup{G}^0 = \dualgroup{G}.
\]
In this way we see that $(G,s,\xi)$ is an endoscopic triple for $G^+$, exactly as required by the theory of twisted endoscopy rephrased in terms of disconnected groups, as in \cite{CHLLRXS26}*{Part~II (Sections 6--9)}.
\end{enumerate}

\subsubsection{Type B,C}
\label{example: B/C}
In this example we treat $G^* = \mathrm{SO}_{2n+1}$ and $G^* = \mathrm{Sp}_{2n}$ together. These groups are connected and split over $F$. 
Fix $N > 2$. 
\begin{enumerate}
\item[($G$).]
    \begin{enumerate}
        \item If $N$ is even and $N=2n$ then set $G^* = \mathrm{SO}_{2n+1} = \mathrm{SO}_{N+1}$.
        In this case $\abs{H^1(F,G^*)}=2$. 
        If $\delta \in Z^1(F,G^*)$ represents the non-trivial class then $G^*_\delta = \mathrm{SO}^E_{2n}$ for a quadratic extension $E/F$.
        Fix any $\delta \in Z^1(F,G^*)$ and set $G= G^*_\delta$.
Then        $\dualgroup{G} = \mathrm{Sp}_{N/\BC}$ and $\Lgroup{G} = \dualgroup{G} \times W_F = \mathrm{Sp}_{N/\BC}\times W_F$.
        \item 
        If $N$ is odd and $N = 2n+1$ then set $G^* = \mathrm{Sp}_{2n} = \mathrm{Sp}_{N-1}$ so $\dualgroup{G^*} = \mathrm{SO}_N$.
        In this case $\abs{H^1(F,G^*)}=1$ so we set $G= G^*$.
Then $\dualgroup{G} = \mathrm{Sp}_{N/\BC}$ and $\Lgroup{G} = \dualgroup{G} \times W_F = \mathrm{SO}_{N/\BC}\times W_F$.
    \end{enumerate}
\item[($G^+$).]
    $G^+ = \GL_{N} \times \langle{\theta}\rangle$ where $\theta\in \Aut(\GL_{N})$ is defined by
    $\theta(g) = J_N\, \,^tg^{-1}\, J_N^{-1}$;
    here, as above (and below), $J_N$ is the antidiagonal matrix with alternating signs.
    The dualgroup is 
    $\dualgroup{G^+} = \GL_{N/\BC} \times \langle{\hat\theta}\rangle$ where $\hat\theta\in \Aut(\GL_{N/\BC})$ is defined by
    \[
    {\hat\theta}(g) = \vartheta_N(g) = J_N\, \,^tg^{-1}\, J_N^{-1}.
    \]
\item[($s$).]
%    The L-homomorphism $\xi : \Lgroup{G} \to \Lgroup{G^+}$ is given simply by $\xi(g\times w) = g\times w$.
    Set $s = 1\times {\hat\theta}\in \dualgroup{G^+}$.
    Then
    \[
    Z_{\dualgroup{G^+}}(s)^0 = \dualgroup{G} = \dualgroup{G^0}.
    \]
    In this way we see that $(G,s,\xi)$ is an endoscopic triple for $G^+$. 
\end{enumerate}

\subsubsection{Type D}\label{example: D}
    To illustrate the importance and utility of allowing disconnected groups in our framework, in this example we show how to recognize pure even orthogonal groups groups as (twisted) endoscopic subgroups of general linear groups.
    \begin{enumerate}
        \item[($G$).]
        Let $\alpha \in F^\times/(F^\times)^2$ be a square class for $F$. 
        For $n\geq 2$, let $G^* = \mathrm{O}_{2n}^{\alpha}$ be corresponding quasisplit group over $F$, split over $E \ceq F(\sqrt{\alpha})$:
\[
\mathrm{O}_{2n}^\alpha \ceq \{ g\in \GL_{2n} \tq {J}_{2n,\alpha} \, \,^tg^{-1}\,{J}_{2n,\alpha}^{-1} = g \},
\]        
where ${J}_{2n,\alpha}$ is given in \cite{CHLLRXS26}*{Section 17.3.4}.
Specifically, if $\alpha$ is the trivial class, in which case $E=F$, then ${J}_{2n,\alpha} = J_{2n,1}$ is the antidiagonal matrix with non-zero entries $1$, denoted by $\tilde{J}_{2n}$ in \cite{CHLLRXS26}*{Section 17.3.4}; if $\alpha$ is a non-trivial class, in which case $E/F$ is quadratic, then $J_{2n,\alpha}$ is the matrix denoted by $\tilde{J}_{2n,\alpha}$ in \cite{CHLLRXS26}*{Section 17.3.4}.
Note that $G^*$ is disconnected with identity component ${G^*}^0 = \mathrm{SO}^\alpha_{2n}$.
     The image of $H^1(F,{G^*}^0) \to H^1(F,G^*)$ has cardinality $2$.
        Now allowing the pure inner form $\delta$ to be arbitrary, set $G= G^*_\delta$
         \item[($\Lgroup{G}$).]
        The dual group for $G$ is $\dualgroup{G} = \mathrm{O}_{2n/\BC}$ equipped with the action of $W_F$ that factors through the quotient to $\Gal(E/F) = \{ 1, c\}$ where the action of $c\ne 1$ is given by
        \[
        w_c(g) = w_\alpha\, g\, w_\alpha^{-1}
        \]
        where $w_\alpha$ is given in \cite{CHLLRXS26}*{Section 17.3.4}.
       This element $w_\alpha \in \mathrm{O}_{2n/\BC}$ determines an isomorphism 
       \[
       \mathrm{O}_{2n/\BC} \iso \mathrm{SO}_{2n/\BC}\rtimes \Gal(E/F).
       \]
       The L-group for $G$ is $\Lgroup{G} = \dualgroup{G} \rtimes W_F$ for this action of $W_F$ on $\dualgroup{G} = \mathrm{O}_{2n/\BC}$.
       Note that $W_F$ acts trivially on the component group of $\dualgroup{G} = \mathrm{O}_{2n/\BC}$ which we have identified with $\Gal(E/F)$.
        \item[($G^+$).]
        In this case, $N=2n$ and $G^+ = \GL_{2n/F}\rtimes \langle{\theta}\rangle$ for the action 
        $\theta(g) = J_N\, \,^tg^{-1}\, J_N^{-1}$,         
        where, as in Examples~\ref{example: unitary} and \ref{example: B/C}, $J_N$ is the antidiagonal matrix with alternating signs.
        \item[($\Lgroup{G^+}$).]
        The dual group for $G^+$ is $\dualgroup{G^+} = \GL_{N/\BC}\rtimes\langle{\hat\theta}\rangle$ for the action given by 
        \[
        {\hat\theta}(g) = \vartheta_{N}(g) = J_N \, \,^tg^{-1}\, J_N^{-1}.
        \]
        The L-group for $G^+$ is $\Lgroup{G^+} = \dualgroup{G^+}\times W_F$; note that $W_F$ acts trivially on the component group of $\dualgroup{G^+} \iso \langle{\hat\theta}\rangle$. 
        \item[($\xi$).]
        Consider the L-homomorphism $\xi : \Lgroup{G} \to \Lgroup{G^+}$ given by
        \[
        \begin{array}{rcl}
         \xi : \dualgroup{G}\rtimes W_F &\to& \dualgroup{G^+}\times W_F\\
        g\rtimes w &\mapsto& gh_w\times w
        \end{array}
        \]
        where $h_w = w_\alpha$ if the image of $w$ under $W_F \to \Gal(E/F)$ is non-trivial and  otherwise $h_w$ is trivial.
        \item[($s$).]
        Set $s = t_{2n}\rtimes {\hat\theta}\in \dualgroup{G^+}$ where $t_{2n}$ is the diagonal matrix with alternating signs.
        A simple calculation shows
        \[
        Z_{\dualgroup{G^+}}(s) 
        %= \mathrm{O}_{2n/\BC}\rtimes \langle{\hat\theta}\rangle 
        = \dualgroup{G}\rtimes \langle{\hat\theta}\rangle.
        \]
        This implies
        \[
        Z_{\dualgroup{G^+}}(s)^0 
        %= \mathrm{SO}_{2n/\BC} 
        = \dualgroup{G^0},
        \]
        so we see that $(G^0,s,\xi^0)$ is an endoscopic triple for $G^+$ for $\xi^0 \ceq \xi\vert_{\Lgroup{G^0}} : \Lgroup{G^0} \to \Lgroup{G^+}$.
    \end{enumerate}

\subsection{Langlands parameters for pure classical groups}\label{subsection: Langlands parameters}

We have now seen that pure classical groups $G$ come equipped with an L-homomorphism $\xi : \Lgroup{G}\to \Lgroup{G^+}$ which gives an endoscopic triple $(G^0,\xi^0,s)$ for $G^+$ where $G^+ = \Res_{E/F} \GL_{n/E}$ and further that the function
\[
\begin{array}{rcl}
    \xi_*: \Phi(G) &\rightarrow& \Phi(G^+) \\
    \phi &\mapsto& \xi \circ \phi
\end{array}
\]
is an injection of L-parameters.
In this section we examine the image of this function and use it to describe Langlands parameters for $G$ in concrete terms that will be needed for calculations.

Using \cite{Borel:Corvallis}*{Proposition~8.4} and \cite{CHLLRXS26}*{Definition~5.3(1)}, we see that the codomain of the injection $\xi_* : \Phi(G) \to \Phi(G^+)$ is
\[
\begin{array}{rcl}
\Phi(G^+) 
&=& \Phi(G^0_{\hskip-1pt N})/{\langle{\hat\theta}\rangle}\\
&=& \Phi(\Res_{E/F} \GL_{N/E})/{\langle{\hat\theta}\rangle} \\
&=&
\Phi(\GL_{N/E})/{\langle{\vartheta_N}\rangle}.
\end{array}
\]

\begin{proposition}\label{proposition: phiN}
    Let $G$ be a pure classical group.
    Every Langlands parameter $\phi$ for $G$ is uniquely determined by a representation $\varphi : W_E \to \GL_{N}(\BC)$ such that 
    \[
    \,^{s}\varphi = \varphi,
    \]
    where $s\in \dualgroup{G^+}$ is the semisimple element appearing in the endoscopic triple $(G^0,s, \xi^0)$ for $G^+$. 
\end{proposition}

\begin{proof}
Recall that $s = t\rtimes{\hat\theta}$ and note that this is an element of order $s$ in $\dualgroup{G^+}$.
We have seen that
\[
Z_{\dualgroup{G^+}}(s) = \dualgroup{G}\rtimes \langle{\hat\theta}\rangle.
\]
This means that for every Langlands parameter $\phi : W_F \to \Lgroup{G}$, the composition 
\[
\phi^+\ceq \xi\circ\phi : W_F \to \Lgroup{G^+}
\]
is normalized by $s$.
Conjugation by $s=t\rtimes{\hat\theta}\in \dualgroup{G^+}$ corresponds to the involution $\Int(s)\in \Aut(\dualgroup{{G^+}^0})$ defined by
\[
\begin{array}{rcl}
\Int(s): \GL_N(\BC) &\to& \GL_N(\BC)\\
g &\mapsto& t{\hat\theta}(g)t^{-1}.
\end{array}
\]
Using Shapiro's lemma as explained in \cite{Borel:Corvallis}*{Section~4}, the Langlands parameter $\phi^+ : W_F \to \Lgroup{G^+}$ corresponds uniquely to a Langlands parameter $W_E \to \Lgroup{\GL_{N/E}}$ and thus to a representation 
\[
\varphi : W_E \to \GL_N(\BC).
\]
Since $\dualgroup{{G^+}^0} = \GL_{N/\BC}$, conjugation by the semisimple $s\in \dualgroup{G^+}$ determines the action $\Int(s)$, as above, which in turn acts on representations by
\[
\,^s\varphi(w') \ceq t \vartheta_N(\varphi(w')) t^{-1},
\qquad
\forall w'\in W'_E.
\]
Now
$
\phi \mapsto \phi^+ \mapsto \varphi
$
induces function
\[
\Phi(G) \to \Phi(G^+) \to \Phi(\GL_{N/E})/{\langle{s}\rangle}
\]
It follows from \cite{GGP12}*{Theorem~8.1} that this is injective for pure classical groups $G$ Definition~\ref{definition: pure classical}.
Putting this all together, we see that $\phi$ determines and is determined by $\varphi$ such that $\,^s\varphi = \varphi$.
\end{proof}

\begin{definition}\label{definition: dagger}
For every pure classical group $G$, let 
\[
\varphi \mapsto \varphi^\dagger
\]
be the involution defined on representations  $\varphi : W_E \to \GL_N(\BC)$ defined by
\[
\varphi^\dagger(w') \ceq t \vartheta_N(\varphi(w')) t^{-1},
\qquad
\forall w'\in W'_F,
\]
where $(G^0,t\rtimes{\hat\theta},\xi^0)$ is the endoscopic triple for $G^+$ determined by $G$.
\end{definition}

For the rest of this article, we will adopt the notatinoal convention of identifying a Langlands parameter $\phi \in \Phi(G)$ with the representation $\varphi$ given by Proposition~\ref{proposition: phiN}.
Further, we use the same notation for both when context removes the ambiguity, thus determining the meaning of 
\[
\phi \mapsto \phi^\dagger
\]
as it appears in the next section.

\subsection{Langlands Exponents}\label{sec:GG-exponent-lists}

Here we define the Langlands exponent list $L_\phi$ attached to a Langlands parameter $\phi$, generalized to pure classical groups from the case of unitary groups, given in \cite{DEP25}*{Section~6}. 
In particular, for our purposes of this article, we will need Langlands exponent lists for general linear groups,  related to pure classical groups through twisted endoscopic transfer. As such, in this section $G$ is a pure classical group; note that $\GL_N$ is itself a pure classical group.

Every parameter in image of the embedding $\xi_*:\Phi(G) \to \Phi(\GL_{N/E})$ takes the form
\begin{equation}
\xi_*(\phi) = \left( \bigoplus_{i = 1}^k \phi_{\rho_i} |\cdot|^{c_i} \boxtimes [a_i] \right) \oplus \phi_{\mathrm{temp}} \oplus\left( \bigoplus_{i = 1}^k \phi_{\rho_i}^{\dagger} |\cdot|^{-c_i} \boxtimes [a_i] \right),
\end{equation}
where:
\begin{enumerate}
	\item 
$\phi_{\rho_i}$ is the Langlands parameter in correspondence with an irreducible, unitary, supercuspidal representation $\rho_i$ of $\GL_{r_i}(E)$ for $r_i =\dim\phi_{\rho_i}$;
\item $[a_i]$ is the $a_i$-dimensional irreducible representation of $\SL_2(\CC)$;
\item $\phi_{\mathrm{temp}}$ is a tempered parameter corresponding to a tempered representation of $\GL_{t}(E)$;% for $t = N - 2\sum_{i=1}^k r_ia_i$;
\item the exponents in the terms $|\cdot|^{c_i}$ are chosen so that $c_1 \geq c_2 \geq \dots \geq c_k > 0$.
\end{enumerate}
If $\varphi$ is a Langlands parameter for a general linear group, it enjoys a decomposition 
\[
\varphi = \bigoplus_{i=1}^k \varphi_{\rho_i} \abs{\cdot}^{c_i} \boxtimes [a_i] ,
\]
however a symmetry between the positive and negative exponents $c_i$ may not exist. 
Presently, it will suffice to index the components of this decomposition in the case of general linear groups so that $c_i > 0$ for all $1 \leq i \leq k$, for some $k < K$, and that $c_i \leq 0$ for all $k <i \leq K$. In either case, the positive exponents of the decomposition of Langlands parameters are given by $c_1, \dots, c_k$. Observe that any summand parameter $\phi_{\rho_i}|\cdot|^{c_i}\boxtimes [a_i]$ has dimension
$n_i \ceq \dim(\phi_{\rho_i})\dim([a_i]) = r_ia_i$
as a representation of $W_E\times\SL_2(\CC)$, while the tempered summand $\phi_{\mathrm{temp}}$ contributes only the exponent $0$. 

\begin{definition} 
Let $G$ be a pure classical group. 
The \emph{Langlands exponent list} attached to a parameter $\phi \in \Phi(G)$ is the list
\[
L_{\phi}
:=
[\underbrace{c_1,\ldots,c_1}_{n_1},
\underbrace{c_2,\ldots,c_2}_{n_2},
\ldots,
\underbrace{c_k,\ldots,c_k}_{n_k}] = [c_1^{\,n_1}, c_2^{\,n_2}, \dots, c_k^{\,n_k}],
\]
written in non-increasing order, where $c_i^{\,n_i}$ means that the positive exponent $c_i$ is repeated $n_i$ times. 
\end{definition} 

Note that, for a pure classical group, the Langlands exponent list is defined according to the transfer $\phi \mapsto \varphi$ of Proposition~\ref{proposition: phiN}, as it is in this setting that the exponents of the Langlands parameter naturally occur \cite{CHLLRXS26}*{Section~17.1}. 

As was mentioned at the beginning of this section, Langlands exponent lists are adapted to all pure classical groups from the special case of unitary groups given by \cite{DEP25}*{Section~6}. In this same article, the authors introduce an analogous list of exponents associated with an Arthur parameter, which we likewise generalise to the case of all pure classical groups. 
If $\psi:W_F \times \SL_2(\CC) \times \SL_2(\CC) \to {}^LG$ is an Arthur parameter for $G$, then $\psi$ may be written as 
\[
\psi \cong \bigoplus_{i = 1}^k \phi_{\tau_i} \boxtimes [a_i] \boxtimes [d_i],
\]
following \cite{DEP25}*{Section~6.3}, where 
\begin{enumerate}
\item$\phi_{\tau_i}$ is the Langlands parameter associated with the irreducible, unitary, supercuspidal representation $\tau_i$ of $\GL_{t_i}(E)$;
\item $[a_i]$ (resp. $[d_i]$) denotes the unique $a_i$-dimensional (resp. $d_i$-dimensional) irreducible representation of Deligne's (resp. Arthur's) $\SL_2(\CC)$.
\end{enumerate}
Given $\psi$, define $L_\psi$ to be the following concatenated list, where $t_i:=\dim\phi_{\tau_i}$:
\begin{equation}\label{eq:Arthur-exponent-list}
L_\psi := \bigsqcup_{i = 1}^k \left[\frac{d_i-1}{2}-j\ \middle|\ j\in\ZZ_{\geq0},\ j<\frac{d_i-1}{2}\right]^{t_ia_i},
\end{equation}
ordered to be non-increasing, where the exponent $t_ia_i$ means that each entry in the list segment is repeated $t_ia_i$ times. 

We now now defined Langlands Exponents for Langlands parameters and Arthur parameters of pure classical groups. Lemma~\ref{lemma: Lphipsi} shows these definitions are consistent with the function $\psi \mapsto\phi_\psi$, defined by
$$\phi_\psi(w,x) = \psi(w,x,d_w), \qquad d_w = \diag(\abs{w}^{1/2}, \abs{w}^{-1/2}).$$
Though \cite{DEP25}*{Conjecture~6.3.4} is originally stated in terms of the list $L_\psi$, presently, it will be convenient to work with the Langlands exponent list for the associated parameter $\phi_\psi$ instead. %Lemma~\ref{lemma: Lphipsi} shows the difference is purely syntactic.

\begin{lemma}\label{lemma: Lphipsi}
Let $\psi: W_F \times \SL_2(\CC) \times \SL_2(\CC) \to {}^L G$ be an Arthur parameter of the form
$$
\psi
\cong
\bigoplus_{i=1}^k
\phi_{\tau_i}\boxtimes[a_i]\boxtimes[d_i].
$$
and let $\phi_\psi$ be its associated Langlands parameter. Then, there is an equality of ordered lists
$$
L_{\phi_\psi}=L_\psi.
$$
\end{lemma}

\begin{proof}
Using standard properties of irreducible representations of $\SL_2(\CC)$ \cite{FH91}*{Section~11.1}, evaluating $[d_i]$ at
$
d_w=\diag\left(\abs{w}_F^{1/2},\abs{w}_F^{-1/2}\right)
$
gives
$$
[d_i](d_w)
\cong
\bigoplus_{j=0}^{d_i-1}
\abs{w}_F^{\frac{d_i-1}{2}-j},
$$
where $
d_i-1,\ d_i-3,\ \ldots,\ 1-d_i$ are the weights of the $\SL_2(\CC)$-representation $[d_i]$.
It follows that
$$
\phi_\psi
\cong
\bigoplus_{i=1}^k
\bigoplus_{j=0}^{d_i-1}
\phi_{\tau_i}|\cdot|_F^{\frac{d_i-1}{2}-j}
\boxtimes[a_i],
$$
where $\phi_{\tau_i}$ is the Langlands parameter for $\tau_i$, a tempered representation of $\GL_{t_i}(E)$ with $t_i=\dim\phi_{\tau_i} \in \NN$.  For each $i$, the exponents
$$
c_{i,j} = \frac{d_i-1}{2}-j,
\qquad
0\leq j\leq d_i-1,
$$
occur in opposite pairs, using the duality property of the operator $\phi \mapsto \phi^\dagger$. Each summand with positive exponent exponent $c_{i,j}$ has dimension
$$
\dim(\phi_{\tau_i})\dim([a_i])
=
t_ia_i.
$$
Thus, each positive exponent $c_{i,j} = (d_i -1)/2 - j$ occurs in $L_{\phi_\psi}$ with multiplicity
$
n_{i,j}=t_ia_i,
$
and we may therefore rearrange the entries in $L_{\phi_\psi}$ as the concatenated list
$$
\bigsqcup_{i=1}^k
\left[\frac{d_i-1}{2}-j\ \middle|\ j\in\ZZ_{\geq0},\ j<\frac{d_i-1}{2}\right]^{t_ia_i},
$$
which is precisely the rearranged list $L_\psi$ from Equation~\eqref{eq:Arthur-exponent-list}, by definition. Since both lists $L_{\phi_\psi}$ and $L_\psi$ have their entries ordered in descending order, $L_{\phi_\psi}=L_\psi$.
\end{proof}

These lists built from the exponents of Langlands parameters will be the primary combinatorial objects we will compare with other structures built from the same parameters. As such, we require a method to compare these lists. This method likewise comes to us from \cite{DEP25}*{Section~6}, especially \cite{DEP25}*{Definition~6.1.3}, and is accomplished by simply comparing the partial sums of all the exponents that appear in these lists.

\begin{definition}\label{def:GG-order}
Let $\phi \in \Phi(G)$ be a Langlands parameter, and let $L_\phi = (c_i^{\,n_i})_{i = 1}^k$ be the associated Langlands exponent list, where $n_i=r_ia_i$. Then, for each $k\geq 1$, define
\[
\sigma_k(L_\phi) := \sum_{j = 1}^k (L_\phi)_j,
\]
where $(L_\phi)_j$ denotes the $j$-th entry of the expanded ordered list, with trailing zeros beyond its length, and define $\sigma_0(L_\phi)=0$ in the case that $k = 0$. For two such lists $L_{\phi_1}$ and $L_{\phi_2}$, associated to a pair of Langlands parameters $\phi_1$ and $\phi_2$, write $L_{\phi_1} \leq L_{\phi_2}$ if and only if $\sigma_k(L_{\phi_1}) \leq \sigma_k(L_{\phi_2})$ for every $k\geq 1$. This defines the \emph{Langlands exponent preorder} on $\Phi(G)$, written as 
\[
\phi_1 \leq_{\mathrm{LE}} \phi_2 \qquad \Longleftrightarrow \qquad L_{\phi_1} \leq L_{\phi_2}.
\]
\end{definition}

It is easy to see that this also defines a preorder on the set of Arthur parameters attached to $\lambda$, denoted $\Psi_\lambda(G)$, using the convention
\[
\psi_1 \leq_{\mathrm{LE}} \psi_2
\qquad \Longleftrightarrow \qquad 
\phi_{\psi_1} \leq_{\mathrm{LE}} \phi_{\psi_2}. 
\]
Remarkably, the Langlands exponent preorder differs from other common partial orders attached to sets of Arthur parameters. In particular, the preorder is distinct from the four orders discussed in \cite{HLLZ25}, namely the \emph{closure order}, the \emph{operator order}, the \emph{Deligne order}, and the \emph{dual Arthur order}. This is explained in Section~\ref{appendix:orders}.
\begin{example}\label{example:1}
For an unramified quadratic extension $E/F$,
take the group $G=\mathrm{U}_8^{E/F}$ and consider the following
Langlands parameters:
\begin{align*}
\phi_A
&= \left(|\cdot|_E^{1/2}\boxtimes[1]\right)
 \oplus \left(1\boxtimes[2]\right)
 \oplus \left(1\boxtimes[4]\right)
 \oplus \left(|\cdot|_E^{-1/2}\boxtimes[1]\right),\\[6pt]
\phi_B
&= \left(|\cdot|_E^{1/2}\boxtimes[3]\right)
 \oplus \left(1\boxtimes[2]\right)
 \oplus \left(|\cdot|_E^{-1/2}\boxtimes[3]\right).
\end{align*}
By definition, their Langlands exponent lists are given by
\[
\begin{aligned}
L_{\phi_A}
&=\left[\frac12,0,0,0\right],
&
L_{\phi_B}
&=\left[\frac12,\frac12,\frac12,0\right],
\end{aligned}
\]
padding the end of the list with zeroes as appropriate. Taking successive sums of the first $k$ terms of each list, we can compile the results in the following tuples:
\[
\begin{aligned}
\bigl(\sigma_k(L_{\phi_A})\bigr)_{k=1}^{4}
&=\left[\frac12,\frac12,\frac12,\frac12\right],\\[4pt]
\bigl(\sigma_k(L_{\phi_B})\bigr)_{k=1}^{4}
&=\left[\frac12,1,\frac32,\frac32\right].
\end{aligned}
\]
Comparing each successive point-wise entry of these tuples, we conclude that
\[
\phi_A\leq_{\mathrm{LE}}\phi_B
\]
since $\sigma_k(L_{\phi_A})\leq\sigma_k(L_{\phi_B})$ for all $1\leq k\leq 4$.
\end{example}

\subsection{Cuspidal Reduction}\label{ssec:cuspidalreduction}

In this section we show that Langlands exponent lists are compatible with \emph{unramification of Langlands parameters}\index{$\phi^{\ur}$, unramification of the parameter $\phi$}.
The reason for making this reduction is that much of the combinatorics, as well as the geometry introduced in the next section, is independent of this reduction, thus providing a more pleasing description of our result upon this reduction, at least insofar as notation is concerned. 
This will be useful when it comes time to organize Langlands parameters according to their cuspidal support.
\begin{lemma}\label{lem:concatenation}
Let $\phi_1, \phi_2 \in \Phi_\lambda(G)$ be a pair of Langlands parameters, taken to be of the form 
\[
\phi_1 = \sum_{\rho} \phi_{1,\rho} \abs{\cdot}^{c_{1,\rho}} \boxtimes [a_{1,\rho}] , \qquad \phi_2 = \sum_{\rho} \phi_{2,\rho}\abs{\cdot}^{c_{2,\rho}} \boxtimes [a_{2,\rho}],
\]
where the $\rho$ runs over some common finite set of (not necessarily unique) unitary parameters. Suppose that for each $\rho$, the associated summand parameters appearing in the above decomposition $\phi_1$ and $\phi_2$, respectively, have Langlands exponent lists that satisfy
\[
   L_{\phi_1, \rho} \ceq L_{\phi_{1,\rho} \abs{\cdot}^{c_{1,\rho}} \boxtimes [a_{1,\rho}]} \leq
   L_{\phi_{2,\rho}\abs{\cdot}^{c_{2,\rho}} \boxtimes [a_{2,\rho}]} =: L_{\phi_2, \rho},
\]
using the comparison of lists from Definition~\ref{def:GG-order}. Then $L_{\phi_1} \leq L_{\phi_2}$, which is to say that $\phi_1 \leq_{\mathrm{LE}} \phi_2$ whenever $L_{\phi_1, \rho} \leq L_{\phi_2, \rho}$ for every $\rho$. 
\end{lemma}

\begin{proof}
Take the $k$-largest entries of $L_{\phi_1}$, padding the constituent lists with zeros as necessary, and let $k_\rho$ denote the number of entries that arise from the constituent list $L_{\phi_1, \rho}$. Then, by construction, 
\[
    k = \sum_{\rho} k_\rho , \quad \sigma_k(L_{\phi_1}) = \sum_{\rho} \sigma_{k_\rho}(L_{\phi_1, \rho}) , 
\]
where the latter identity holds since the largest $k_{\rho}$ in the constituent list $L_{\phi_1, \rho}$ must certainly be the largest $k_\rho$ entries of the ambient list $L_{\phi_1}$ arising from this constituent. Now, the assumption $L_{\phi_1, \rho} \leq L_{\phi_2, \rho}$ for every $\rho$ is precisely the statement that
\[
\sigma_r(L_{\phi_1, \rho}) \leq \sigma_r(L_{\phi_2, \rho})
\]
for every $r$. From this, we get the desired inequality: 
\begin{align*}
\sigma_{k}(L_{\phi_1}) & = \sum_{\rho} \sigma_{k_{\rho}}(L_{\phi_1, \rho})  \leq \sum_{\rho} \sigma_{k_{\rho}}(L_{\phi_2, \rho}) \leq \sigma_{k}(L_{\phi_2}).
\end{align*}
Here, the second inequality occurs since the sum $\sum_\rho\sigma_{k_\rho}(L_{\phi_2,\rho})$ is given by the sum of some collection of $k$ terms appearing in the list $L_{\phi_2}$, and thus must certainly be dominated by the sum of the $k$ largest terms appearing in the same list. 
\end{proof}
One should note that the reverse implication does not hold as it is not hard to find Langlands parameters $\phi_1, \phi_2 \in \Phi(G)$ so that $L_{\phi_1} \leq L_{\phi_2}$, but so that $L_{\phi_1, \rho} \not\leq L_{\phi_2, \rho}$ for some cuspidal line $\rho$. Nonetheless, for the purposes of this paper, it will most often suffice to work assuming that every summand of the Langlands parameters we are working with share a common representation of the Weil group, and reduction we will refer to as \emph{cuspidal reduction}. In particular, if  Langlands parameter $\phi \in \Phi(G)$ may be written as 
\[
\phi = \bigoplus_{i} \phi_\rho \abs{\cdot}^{c_i} \boxtimes [a_i] ,
\]
so that every summand shares a common $\phi_\rho$, we say that this parameter is \emph{cuspidally reduced.}

\subsection{Uunramification}\label{ssec:unramification}

As is often the case with Langlands parameters, we would like to further reduce our arguments to the case of unramified parameters. To do this, similar to \cite{HLLZ25}*{Section~4.2} and \cite{CFMMX22}*{Section~5}, take any Langlands parameter $\phi \in \Phi(G)$ whose summands enjoy a common representation of $W_F$, so that we have the decomposition
\[
\phi = \bigoplus_{i} \phi_\rho \abs{\cdot}^{c_{i}} \boxtimes [a_i].
\]
Then, the \emph{unramification} of $\phi$ simply replaces the $\phi_\rho$ by the trivial representation of the Weil group:
\begin{equation}\label{eqn:unramificationDef} 
    \phi^{\ur} \ceq \bigoplus_i \abs{\cdot}^{c_i} \boxtimes [a_i].
\end{equation}
\begin{lemma}\label{lem:unramification}
    Let $\phi_1, \phi_2 \in \Phi(G)$ be a pair of cuspidally reduced Langlands parameters. Then, 
    \[
\phi_1 \leq_{\mathrm{LE}} \phi_2 \qquad \Longleftrightarrow \qquad \phi_{1}^{\ur} \leq_{\mathrm{LE}} \phi_2^{\ur}.
    \]
\end{lemma}

\begin{proof}
Let $d=T_\rho = \dim \phi_\rho$. By construction, the exponent list
$L_{\phi_i}$ is obtained from $L_{\phi_i^{\ur}}$
by repeating each entry $d$ times. Suppose $\phi_1^{\ur}\leq_{\mathrm{LE}}\phi_2^{\ur}$.
Let $n\geq 0$ be arbitrary, and, by division, write
$n=dk+r$, where $0\leq r<d$. Then
\begin{align*}
\sigma_n(L_{\phi_1})
&=(d-r)\sigma_k(L_{\phi_1^{\ur}})
  +r\sigma_{k+1}(L_{\phi_1^{\ur}})\\
&\leq (d-r)\sigma_k(L_{\phi_2^{\ur}})
  +r\sigma_{k+1}(L_{\phi_2^{\ur}})\\
&=\sigma_n(L_{\phi_2}).
\end{align*}
Hence $\phi_1\leq_{\mathrm{LE}}\phi_2$, since $n$ was chosen arbitrarily. Conversely, suppose $\phi_1\leq_{\mathrm{LE}}\phi_2$.
Then, for every $k\geq 0$,
\[
d\,\sigma_k(L_{\phi_1^{\ur}})
=\sigma_{dk}(L_{\phi_1})
\leq \sigma_{dk}(L_{\phi_2})
=d\,\sigma_k(L_{\phi_2^{\ur}}).
\]
Dividing by $d$ gives
$\phi_1^{\ur}\leq_{\mathrm{LE}}\phi_2^{\ur}$.
\end{proof}

\section{Vogan Varieties for Pure Classical Groups}%\label{sec:quiverVarieties}

As detailed in \cites{CHLLRXS26,CFMMX22}, following \cite{Vogan:Langlands}, the Galois side of the local Langlands correspondence can be reinterpreted using geometric data. It is through this geometry that we will be able to exploit the symmetric nature of Langlands parameters for classical groups and develop an independent preorder on the same set of parameters to compare with the Langlands exponent preorder and Langlands exponent lists. In this section, we show that this geometric interpretation of twisted endoscopy and the Langlands correspondence realizes Vogan varieties for pure classical groups as subvarieties of type $A$ quiver varieties, identified as the fixed point points of an involution on the latter. 

\subsection{Infinitesimal Parameters and Vogan Varieties}\label{ssec:VV}

In this section, $G$ can be any reductive group over $F$ pure to its quasisplit form $G^*$ as discussed in Section~\ref{sec:classical}; in particular, it need not be pure classical.
The \emph{infinitesimal parameter} associated with a Langlands parameter $\phi \in \Phi(G)$ is the continuous group homomorphism $\lambda:W_F \to {}^L G$ satisfying
\[
\lambda(w) = \phi(w,d_w), \qquad d_w \ceq \begin{pmatrix}
    |w|^{\frac{1}{2}} & 0 \\ 0& |w|^{-\frac{1}{2}}  
\end{pmatrix}
\]
There are at most finitely many Langlands parameters, up to conjugacy, associated to a common infinitesimal parameter \cite{CHLLRXS26}*{Lemma~10.5}. The set of infinitesimal parameters for a group $G$, meaning the set of associated infinitesimal parameters to the Langlands parameters that live in $\Phi(G)$, will be denoted by $\Lambda(G)$, and let $\Phi_\lambda(G)$ denote the set of Langlands parameters with associated infinitesimal parameter $\lambda$. Pullback along the map $W_F \to W_F \times \SL_2(\CC)$ given by $w \mapsto (w,d_w)$ induces a natural surjection
\[
\Phi(G) \twoheadrightarrow \Lambda(G).
\]

After fixing an infinitesimal parameter $\lambda$, the associated \emph{Vogan variety} is the pair $(V_\lambda, H_\lambda)$ given by
\[
V_\lambda \ceq
\left\{
x\in\widehat{\mathfrak g}
\;\middle|\;
\Ad(\lambda(w))(x)=|w|x
\text{ for all }w\in W_F
\right\},
\qquad
H_\lambda\ceq Z_{\dualgroup{G}}(\lambda).
\]
where $Z_{\dualgroup{G}}(\lambda)$ means the centralizer of the image of $\lambda$ in ${}^LG$ according to the natural action from the dual group $\dualgroup{G}$. With the $H_\lambda$-action on $V_\lambda$ inherited through the natural $\dualgroup{G}$ action on $\widehat{\mathfrak{g}}$, the pair $(V_\lambda, H_\lambda)$ forms a prehomogeneous vector space \cite{CHLLRXS26}*{Section~2}. Since the Langlands correspondence examines not individual Langlands parameters, but conjugacy classes of Langlands parameters, we get a geometric characterization of Langlands parameters given by
\begin{equation}
\Phi_\lambda(G) \xrightarrow[]{\sim} \text{Orb}_{H_\lambda}(V_\lambda) ; \quad \phi \mapsto C_\phi ,
\end{equation} 
where $\Phi_\lambda(G)$ denotes the set of conjugacy classes of Langlands parameters $\phi$ associated with the infinitesimal parameter $\lambda$, and $\text{Orb}_{H_\lambda}(V_\lambda)$ denotes the set of $H_\lambda$-orbits in $V_\lambda$.

One of the celebrated breakthroughs in this geometric description of the Langlands correspondence is that we can in fact refine this correspondence further in a way that allows us to distinguish between distinct classes of irreducible representations that appear in a common $L$-packet: for a Langlands parameter $\phi$, let $\Pi_\phi(G) \subset \Pi(G)$ denote its associated $L$-packet (\emph{i.e.}, the fibre of $\phi$ along the reciprocity map the Langlands correspondence predicts). Then, there is a canonical bijection
\[
\Pi_\phi(G) \xrightarrow{\sim} \operatorname{Irr}(\textbf{Loc}^\delta_{H_\lambda}(C_\phi))
\]
where $\operatorname{Irr}(\textbf{Loc}^\delta_{H_\lambda}(C_\phi))$ denotes the set of isomorphism classes of irreducible objects in the category $\textbf{Loc}_{H_\lambda}(C_\phi)$ of $H_\lambda$-equivariant local systems on $C_\phi$ whose central characters, in the sense of \cite{Ste26}, coincide with the pure inner form $\delta$ determining $G = G^*_\delta$ itself; recall from Section~\ref{sec:classical} that $G^*$ is quasisplit, see also \cite{CHLLRXS26}*{Definition~3.5}.

% An infinitesimal parameter $\lambda\in \Xi(G ,F)$ is said to be unramified if each of its associate Langlands parameters is unramified, which is to say that each Langlands parameter is trivial on the inertial subgroup $I_F \subset W_F$. Due to Lemma~\ref{lem:unramification}, it suffices to restrict to the case where $\lambda$ is unramified

\subsection{Folding Vogan varieties}\label{ssec:folding}

Recall from Section~\ref{sec:classical} that every pure classical group $G$ determines the semisimple element $s\in \dualgroup{G^+}$ appearing in the endoscopic triple $(G^0,s,\xi^0)$ for $G^+$.
In Definition~\ref{definition: dagger} we used $s$, or rather $\Int(s)$, to define an involution in $ \Aut(\dualgroup{{G^+}^0)}$, denoted by the same symbol, and he operation $\phi \mapsto \phi^\dagger$ on Langlands parameters for $\GL_{N/E}$.
In this section explain how to use this involution to fold Vogan varieties for general linear groups in such a way that we recover the Vogan varieties for pure classical groups.

Let $\lambda$ be an infinitesimal parameter for $G$, as in Section~\ref{ssec:VV}.
Let $\lambda^+$ be the representation of $\GL_{N}(\CC)$ determined by an application of Proposition~\ref{proposition: phiN} to $\lambda$.
\[
\Lambda(G) \hookrightarrow \Lambda(\GL_{N/E}), \quad \lambda \mapsto \lambda^+.
\]

As described in \cite{CHLLRXS26}*{Section~15.1} and above, now $s\in \dualgroup{G^+}$ determines an algebraic involution of $V_{\lambda^+}$, which here we refer to as a \emph{folding of $V_{\lambda^+}$}:\index{folding $V_{\lambda^+}$}
 \[
s : V_{\lambda^+} \xrightarrow{\sim} V_{\lambda^+},
\]
Let us refer to the the fix $V_{\lambda^+}^{s}$ of this folding $s$ as the \emph{crease of the folding}.\index{crease of a folding}
%Proposition~\ref{prop:VoganFixedPoints} shows that the crease of the folding is $V_{\lambda}$.
Table~\ref{tab:vogan-involutions} makes this folding explicit for each pure classical group $G$.
In Section~\ref{ssec:PU3ramified} we calculate an example.

\begin{proposition}\cite{CHLLRXS26}*{Section~15.1}\label{prop:VoganFixedPoints}
Let $\lambda$ be an infinitesimal parameter for $G$.
Then the crease of the folding $s$ of $V_{\lambda^+}$ is $V_{\lambda}$. 
More precisely, there is an $H_\lambda$-equivariant isomorphism of varieties 
\[
V_\lambda  \cong V_{\lambda^+}^{s} 
\]
and an embedding of algebraic groups $H_{\lambda}\to H_{\lambda^+}^{s}$.
\end{proposition}

\begin{table}[ht]
    \label{tab:vogan-involutions}
    \caption{Involutions on the general linear
    Vogan varieties associated with transfer from pure classical groups.}
        \centering
     \renewcommand{\arraystretch}{1.5}
    \begin{tabular}{|c|c|c|}
\hline
Type &     $G$ & $s \in \Aut(V_{\lambda^+})$\\
\hline
\hline
A &
$\mathrm{U}_N^{E,H}$ & $s(x) = - J_{N}\, \,^tx\, J_{N}^{-1}$ \\
B &     
$\SO^E_{2n+1}$ & $s(x) = - J_{2n}\, \,^tx\, J_{2n}^{-1}$\\
C  &    
$\Sp_{2n}$ & $s(x) = - J_{2n+1}\, \,^tx\, J_{2n+1}^{-1}$\\
D   &  
$\mathrm{O}^\alpha_{2n,\delta}$ & $s(x) = - t_{2n} J_{2n}\, \,^tx\, J_{2n}^{-1} t_{2n}^{-1}$ \\
\hline
    \end{tabular}
\end{table}

\subsection{Quiver varieties}\label{sec:quiverVarieties}

The variety $V_{\lambda^+}$ may be realized as a quiver variety.
%ven \cite{CR1}*{Lemma~6.3}, it suffices to assume that $\lambda^+$ is unramified. 
Let $Q$ be the equioriented type $A$ quiver whose vertices are indexed by the distinct exponents appearing in $\lambda^+(\mathrm{Frob})$, and let $d_\lambda$ be the dimension vector whose coordinates are given by the multiplicity of the corresponding exponent in the same. Then, by \cite{CR1}*{Section~2}, we have an isomorphism of isomorphism of varieties (resp. algebraic groups) 
\[
V_{\lambda^+} \cong \Rep(Q, d_{\lambda^+}), \qquad H_{\lambda^+} \cong \prod_{d_i \in d_{\lambda^+}} \GL_{d_i}(\CC)
\]
where $d_i \in d_{\lambda^+}$ means the indexing set of this product runs over all entries of the dimension vector. 
Crucially, given the result of Proposition~\ref{prop:VoganFixedPoints} above, we may always realize the Vogan variety $V_\lambda$ as the fixed-point subvariety of the type $A$ quiver variety $V_{\lambda^+}$ determined by $s$, which is to say that there is a canonical $H_\lambda$-equivariant embedding of varieties: 
\[
V_\lambda \hookrightarrow V_{\lambda^+}.     
\]
For this reason, $V_\lambda$ is sometimes referred to as a \emph{symmetric quiver variety} (\emph{c.f.}, \cite{DW02}), obtained by \emph{folding}\index{folding} the type A quiver variety $V_{\lambda^+}$ by the automorphism $s\in \Aut(V_{\lambda^+})$.
The resulting association with the representation theory of $Q$ will provide the necessary relationship with Langlands exponent lists, as detailed throughout Section~\ref{sec:Section3}.
In this was we have the following characterization of Vogan varieties for pure classical groups: 
\[
V_\lambda \xrightarrow{\sim} V_{\lambda^+}^{s} \hookrightarrow V_{\lambda^+} \xrightarrow{\sim}  \Rep(Q, d_\lambda) , 
\]
where all morphisms in the above diagram are
$H_\lambda$-equivariant with respect to the
embedding $H_\lambda\hookrightarrow H_{\lambda^+}$.

\subsection{Worked example: U(3)}
\label{ssec:PU3ramified}

We expand on the construction above in the case that $F$ has odd residual characteristic and $G= \mathrm{U}^{E}_3$ where $E/F$ a \emph{ramified} quadratic extension
of $p$-adic fields and where 
\[
\lambda : W_F\to \Lgroup{\mathrm{U}^{E}_3} = \GL_3(\CC)\times W_F
\]
is trivial on the inertia subgroup $I_F$ and the image of frobenius in $\GL_3(\CC)$ is $\diag(q,\, 1,\, q^{-1})$.
This is the local situation left conditional in
\cite{EP22}*{Remark~5.8} where the temperedness of the ramified
local factors is assumed rather than proved. Everything below is a direct, unconditional computation.
This is a special case of the construction studied extensively in \cite{CS24}.
 
Let $\lambda^+ : W_E \to  \GL_3(\CC)$
be the representation determined by $\lambda$ using Proposition~\ref{proposition: phiN}.
As we have seen, the Vogan variety for $\lambda^+$, and its folding, admits two descriptions.
The first used root spaces.
\[
V_{\lambda^+} 
= 
\left\{ 
\begin{pmatrix} 
 0 & x_{1} & 0 \\
 0 & 0 & x_{2} \\
 0 & 0 & 0	
 \end{pmatrix}
 \Bigg\vert
 x_{12}, x_{23} 
\right\}
=
\mathfrak{u}_{\alpha_1} \oplus \mathfrak{u}_{\alpha_2},
\]
equipped with the action $H_{\lambda^+} = \dualgroup{T^+} = \GL_{1/\CC}^3$ given by conjugation
\[
t\cdot (x_{1},x_{2}) = (\alpha_1(t)x_1, \alpha_2(t)x_2). 
\]
The folding $s$ can be read off Table~\ref{tab:vogan-involutions} from which we see 
\[
s(x_1,x_2) = (x_2,x_1).
\]
The action of $s$ on $H_{\lambda^+}$ is $s(t_1,t_2,t_3) = (t_3^{-1},t_2^{-1}, t_1^{-1})$ so now we see
\[
H_{\lambda^+}^{s} \iso \GL_1 \times \mathrm{O}_1.
\]
The quiver perspective explains this component group phenomenon very well. First, write
\[
\Rep(Q,d_{\lambda^+}) = V_{\lambda^+}
=
\Hom(E_{-1}, E_{0}) \oplus \Hom(E_{0}, E_{1}),
\]
where $E_{-1}$, $E_{0}$ and $E_{-1}$ are the eigenspaces of $\lambda^+(\Frob_E)$ ordered by the weights $-1,0,1$.
In this case the folding $s$ acts by merging the two outer vertices into one general linear factor.
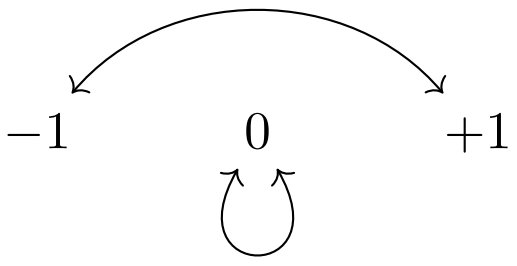
\[
\begin{tikzcd}
  -1 \arrow[rr, leftrightarrow, bend left=50] & 0 \arrow[leftrightarrow, loop, out=-120, in=-60, distance=2.5em] & +1
\end{tikzcd}
\]
However, as the folding of the quiver shows, the self-fixed middle vertex contributes an orthogonal factor. 
This falls out from the root space perspective by a direct calculation, but the folded quiver perspective is more conceptual and also gives $H_{\lambda^+}^s$ directly.

From this calculation we see that there are two Langlands parameters for $G$ with the given intfinitesimal parameter: $\phi_0$ for the closed $H_\lambda$-orbit in $V_{\lambda}$, which is antitempered; and $\phi_1$ for the open $H_{\lambda}$ orbit in $V_{\lambda}$, which is tempered.
The Langlands exponents for these parameters are 
\[
L_{\phi_0}= [1] \qquad\text{and}\qquad L_{\phi_1} = [0].
\]
 
We close this example with a comment on the corresponding representations.
There are \emph{four} irreducible $H_\lambda$-equivariant perverse sheaves on $V_{\lambda}$: two with Langlands parameter $\phi_0$, and we shall denote these by $\pi_0^{\pm 1}$ and two with Langlands parameter $\phi_1$, and we shall denoted these by $\pi_1^{\pm 1}$.
Of these, $\pi_1^+$ and $\pi_0^+$ are representations of $\mathrm{U}_3^{E}(F)$ while $\pi_1^+$ and $\pi_0^+$ are representations of $\mathrm{U}_3^{E,H}(F)$; this is explained in \cite{Ste26}.

\section{Harder--Narasimhan Stability for Quiver Varieties}\label{sec:Section3} In this section we outline a special case of the Harder-Narasimhan filtration for quiver varieties. This special case equips Vogan varieties for pure classical groups with such a filtration that captures the combinatorics embedded in the geometric data in such a fashion that describes the behaviour of the Langlands exponent parameter within an Arthur packet. To begin, we provide a general overview of the construction of Harder-Narasimhan filtrations for type $A$ quivers, following \cite{Rei03} throughout. 

\subsection{Stability Conditions and Harder-Narasimhan Filtrations}
Let $Q$ be an equioriented type $A$ quiver, or finite disjoint union thereof, and write $Q_0$ (resp. $Q_1$) to denote its corresponding set of vertices (resp. set of arrows). Write $M_i$ to denote the vector space assigned to vertex $i \in Q_0$ and set $d_{i}(M) = \dim_{\CC} M_{i}$. Define the \emph{dimension vector for} $M$ to be a $|Q_0|$-tuple
\begin{equation}\label{eqn:dimensionVectorDef}
d_M \ceq (d_1(M), d_2(M), \dots , d_{\abs{Q_0}}(M)) 
\end{equation}
From these dimension vectors, we construct a linear form $\dim:\ZZ^{\oplus Q_0} \to \RR$, obtained by varying the dimensions of the representation at each vertex and taking the formal sum of their entries: 
\begin{equation}\label{eqn:dimForm}
\dim:\ZZ^{Q_0}\longrightarrow \ZZ \subset \RR ,\qquad
d\longmapsto\sum_{i\in Q_0}d_i.
\end{equation} 
For now, let $\Theta: \ZZ^{\oplus Q_0} \to \RR$ be an arbitrary linear form, and, analogously, write
\[
\Theta(M) \ceq \Theta(d_M).
\]
On the restricted domain $d \in \NN Q_0 \setminus \{0\}$, the \emph{slope function} associated with the choice of linear form $\Theta$ is the quotient
\[
\mu(d) := \frac{\Theta(d)}{\dim(d)},
\]
in the case that $d$ is non-trivial, and with the convention that $\mu(d) = 0$ in the particular case where $d$ is the zero vector. For any representation $M$ of $Q$, abbreviate our notation so that
$$
\mu(M) \ceq \mu(d_M).
$$
\begin{definition}
A representation $M$ is said to be \emph{semistable} if $\mu(N) \geq \mu(M)$ for every proper subrepresentation $0 \neq N \subset M$, and \emph{stable} if the defining inequality is strict. A \emph{Harder--Narasimhan filtration} of a representation $M$ of $Q$ is any filtration
\[
0 = M_s \subset M_{s-1} \subset \dots \subset M_1 \subset M_0 = M
\]
such that every quotient $F_k \ceq M_{k-1}/M_k$ is semistable and
\[
\mu(F_1) > \mu(F_2) > \dots > \mu(F_s) .
\]
\end{definition}

In \cite{Rei03}*{Proposition~2.5} it is demonstrated that every finite-dimensional representation of an acyclic quiver has a unique Harder--Narasimhan filtration. As such, using the notation above, denote by
\[
d_M^* = (d_{F_1},\dots,d_{F_s})
\]
the tuple of dimension vectors attached to the subquotients $F_i = M_{i-1}/M_i$, as defined in Equation~\ref{eqn:dimensionVectorDef}, for each $1 \leq k \leq s$. Then, $d_M^*$ is called the \emph{Harder--Narasimhan type} of $M$. By assumption, $\mu(F_i) > \mu(F_{i+1})$ for each successive pair of subquotients in the filtration. 
\begin{definition}\label{def:polygon}
Let $M$ be a reperesentation of $Q$ with Harder--Narasimhan type $d_M^*=(d^1,\dots,d^s)$ define the \emph{Harder--Narasimhan polygon} $P(M)$ associated with with $M$ is the piecewise linear graph joining the vertices
\[
P(M)_k \ceq \left(D_k, \sum_{i=1}^k \Theta(d^i)\right),
\qquad D_k := \sum_{i=1}^k \dim(d^i),\quad D_0=0,
\]
for $k = 0, \dots, s$ and with $P(M)_0 = (0,0)$. For representations $M,N$ of $Q$ of common dimension vector, write
\[
M \leq_{\mathrm{HN}} N 
\]
whenever $P(M)$ lies on or below the polygon $P(N)$, and write $M <_{\mathrm{HN}} N$ if $M \leq_{\mathrm{HN}} N$ but $P(M) \neq P(N)$. 
\end{definition}

\subsection{Harder--Narasimhan Filtrations for Vogan Varieties}
For now, assume that $(V_\lambda,H_\lambda)$ is the Vogan variety associated with an unramified infinitesimal parameter $\lambda: W_F \to \GL_N(\CC)$. Write $q$ for the residue-field cardinality and take $\Frob$ to be arithmetic Frobenius, normalized so that $|\Frob|=q$. 
Let $Q$ be the quiver whose vertices are indexed by the distinct eigenvalues of $\lambda(\Frob)$, and with an arrow $z \to qz$ whenever both eigenvalues $z$ and $qz$ occur. Write $E_z$ to denote the eigenspace associated with $z$ and write $d_z \ceq \dim_{\CC} E_z$. Then, $Q$ may be regarded as a disjoint union of equioriented quivers of type $A$ and the Vogan variety may be regarded as the quiver variety $V_\lambda \cong \Rep(Q,d_\lambda)$ with dimension vector $d_\lambda = (d_z)_{z \in Q_0}$. 

Now, reindex the the vertices in such a way that associates each vertex $z \in Q_0$ with the real number 
\[
s(z) \ceq \log_q\abs{z}.
\]
Then, on each connected component of $Q$, these terms given an indexing ofthe vertices such that each successive vertex differs by a value of precisely $1$, \emph{i.e.}, $s(qz) = s(z)+1$. Accordingly, define the stability form $\Theta_\lambda$ we consider to be the linear form
\begin{equation}\label{eqn:linearFormLambda}
\Theta_\lambda:\ZZ^{Q_0}\longrightarrow\RR,
\qquad
d\longmapsto\sum_{z\in Q_0}s(z)d_z.
\end{equation}
By linearity, to understand the behaviour of this form on the representations of $Q$, it suffices to understand its behaviour on the indecomposable representations of $Q$. 
It is well known that every indecomposable
representation of $Q$ is supported on a single
connected component and is isomorphic to an
interval representation $I[p,q]$, where $p$
and $q$ are the real, endpoints of the interval,
with $p\leq q$. Precisely, on this component,
\begin{equation}\label{eqn:indecomposableDescription}
I[p,q](s) =
\begin{cases}
    \CC & \text{ if } p\leq s\leq q; \\
    0 & \text{ otherwise,}
\end{cases}
\quad 
I[p,q](\alpha) = 
\begin{cases}
1 & \text{ if } p\leq s(\alpha) < q \\
0 & \text{ otherwise,}
\end{cases} 
\end{equation}
and where $s \in Q_0$ is any vertex and $\alpha \in Q_1$ is any arrow, with $s(\alpha) \in Q_0$ denoting the source of the arrow. Then,
\begin{equation}\label{eqn:indecomposableWeight}
\Theta_\lambda(I[p,q]) = \sum_{s=p}^q s = (q-p+1)\frac{p+q}{2},
\end{equation}
using the short-hand $\Theta_\lambda(M)$ to denote $\Theta_\lambda(d_M)$, where $M$ is any representation of $Q$. Likewise, we define the form
\begin{equation}\label{eqn:alphaForm}
\dim_\lambda:\ZZ^{Q_0}\longrightarrow\ZZ,
\qquad d\longmapsto\sum_{z\in Q_0}d_z.
\end{equation}
On the indecomposable interval representations of the sort $I[p,q]$, this form simply counts the number of vertices with non-trivial value in the representation
\[
\dim_\lambda(I[p,q]) = q-p+1.
\]
Using these as the forms for the Harder--Narasimhan filtration produces the slope function, which calculates the centre of the defining interval for the indecomposable interval representations:
\[
\mu_\lambda:\NN^{Q_0} \to \RR;\quad \mu_\lambda(d) = 
\begin{cases}
0 &\text{ if } d = 0 \\
{\Theta_\lambda(d)}/{\dim_\lambda(d)}
& \text{ otherwise.}
\end{cases}
\]
On the same indecomposable $I[p,q]$, we have
\[
\mu_\lambda(I[p,q]) = \frac{\Theta_\lambda(I[p,q])}{\dim_\lambda(I[p,q])} = \frac{p+q}{2}.
\]
To describe the Harder--Narasimhan filtrations defined by $\Theta_\lambda$, an explicit description of the stable and semistable representations determined by this form is required since this will determine the subquotients in the filtration and thus the filtration itself. In particular, we will see that a representation of $Q$ is semistable if and only if its indecomposable summands have a common centre, or equivalently, a common slope within this framework. 
\begin{remark}
Up to the sign and indexing conventions mentioned above, notice that this stability form is very similar to \cite{Rei03}*{Section~2, Example~A}, and, in fact, agrees precisely for connected $Q$, after positive rescaling of the summands defining the form. Once again, our intent with this modification is a comparison with Vogan's geometric interpretation of Langlands parameters which will appear later in this article. 
\end{remark} 
\begin{lemma}\label{lem:stableModules}
The $\mu_\lambda$-stable representations of $Q$ are precisely the representations isomorphic to interval indecomposable modules.
\end{lemma}

\begin{proof}
Let $I[p,q]$ be an interval indecomposable. If $p=q$, then $I[p,q]$ is simple and hence stable. Assume $p<q$. Since the quiver is equioriented in the positive direction, the nonzero proper subrepresentations of $I[p,q]$ are precisely the interval representations
\[
I[r,q],
\qquad
p<r\leq q,
\]
and it is clear how to arrange these modules to form a filtration with simple subquotients. Therefore
\[
\mu_\lambda(I[r,q]) = \frac{r+q}{2}
>
\frac{p+q}{2}
=
\mu_\lambda(I[p,q]).
\]
Thus every successive subrepresentation of $I[p,q]$ in this submodule filtration has strictly larger slope, so $I[p,q]$ is $\mu_\lambda$-stable, by definition. Conversely, assume that $M$ is decomposable, say $M = M'\oplus M''$. For contradiction, assume that both of the following inequalities hold:
\[
    \mu_\lambda(M') > \mu_\lambda(M), \quad \mu_\lambda(M'') > \mu_\lambda(M).
\]
However, linearity of the operators $\Theta_\lambda$ and $\dim_\lambda$ gives
\begin{align*}
    \mu_\lambda(M) & = \frac{\Theta_\lambda(M'\oplus M'')}{\dim_\lambda(M' \oplus M'')}\\
    & = \frac{\Theta_\lambda(M') + \Theta_\lambda(M'')}{\dim_\lambda(M') + \dim_\lambda(M'')}\\
    & = \frac{\dim_\lambda(M')\mu_\lambda(M') + \dim_\lambda(M'')\mu_\lambda(M'')}{\dim_\lambda(M') + \dim_\lambda(M'')}
\end{align*} 
Rearranging this equation gives
\[
 \mu_\lambda(M)\dim_\lambda(M') + \mu_\lambda(M) \dim_\lambda(M'') = \dim_\lambda(M')\mu_\lambda(M') + \dim_\lambda(M'')\mu_\lambda(M'').
\]
But this contradicts the assumed strict inequalities, hence at least one of the inequalities 
\[
 \mu_\lambda(M') \leq \mu_\lambda(M), \quad \mu_\lambda(M'') \leq \mu_\lambda(M).
\]
must hold, so $M$ cannot be stable. We conclude that any stable representation must be indecomposable.
\end{proof}

\begin{proposition}\label{prop:quiverRepSlope}
Let $M$ be a representation of $Q$, chosen in its isomorphism class to satisfy
\[
M =
\bigoplus_{\beta}
I[p_\beta,q_\beta]^{\oplus m_\beta}
\]
and let $c_1>c_2>\cdots>c_r$ denote the distinct slopes of its interval summands. For each $1\leq i \leq r$, let $M_i$ denote the direct sum of all indecomposables in $M$ with centre $c_i$:
\[
M_i\ceq
\bigoplus_{\beta:c_\beta=c_i}
I[p_\beta,q_\beta]^{\oplus m_\beta}.
\]
Then $M_i$ is $\mu_\lambda$-semistable of slope $c_i$. Consequently,
\[
0\subset M_{r}\subset M_r\oplus M_{r-1}
\subset\cdots\subset
M_1\oplus\cdots\oplus M_r=M
\]
is the Harder--Narasimhan filtration of $M$.
\end{proposition}

\begin{proof}
By \cite{Rei03}*{Lemma~2.2}, an extension of two semistable representations of the same slope is again semistable of that same slope. Applying this repeatedly to the split exact sequences arising from the direct-sum decomposition of $M_i$, it follows that $M_i$ is semistable of slope $c_i$. Now define
\[
E_k\ceq M_{k+1}\oplus\cdots\oplus M_r.
\]
for every $0\leq k < r$, with $E_r = 0$. Then, we have $E_{k-1}/E_k\simeq M_k$, and so every successive subquotient is semistable. Furthermore, their slopes satisfy
\[
\mu_\lambda(M_1)=c_1 > 
\mu_\lambda(M_2)=c_2 > 
\cdots >
\mu_\lambda(M_r)=c_r,
\]
by construction. As such,
\[
0=E_r \subset E_{r-1} \subset\cdots\subset E_0=M
\]
satisfies the defining conditions of the Harder--Narasimhan filtration of $M$.
\end{proof}
The Harder--Narasimhan polygon determined by our choice of forms will be the main combinatorial object we will compare with the Langlands parameter lists from Section~\ref{sec:GG-exponent-lists}. Since any indecomposable representation $I[p,q]$ is stable, its Harder--Narasimhan filtration is trivial, and thus the associated polygon is a single line segment:
\[
\begin{aligned}
P_0 &= (0,0), \\
P_1 &= (\dim_\lambda(I[p,q]), \Theta_\lambda(I[p,q]))
:= \left( q-p+1, (q - p +1)\frac{p+q}{2} \right).
\end{aligned}
\]
In the general case, suppose that $M$ is a representation of $Q$ whose decomposition into indecomposables is given by
\begin{equation}\label{eqn:arbitraryDecomposition}
M \cong \bigoplus_{\beta} I[p_\beta,q_\beta]^{\oplus m_\beta}
\end{equation}
For each interval $[p_\beta, q_\beta]$ determining an indecomposable appearing in this decomposition, write its cardinality (the number of vertices) and centre as
$$
a_\beta \ceq q_\beta-p_\beta+1, \qquad c_\beta \ceq \frac{p_\beta+q_\beta}{2},
$$ 
respectively, so that the value of the linear forms and slope function on each indecomposable summand may be written as 
\[
\begin{aligned}
\Theta_\lambda(I[p_\beta,q_\beta]) = a_\beta c_\beta, \quad
\dim_\lambda(I[p_\beta,q_\beta]) = a_\beta, \quad \mu_\lambda(I[p_\beta,q_\beta])=\frac{a_\beta c_\beta}{a_\beta}=c_\beta.
\end{aligned}
\]
Thus, the Harder--Narasimhan filtration of $M$ simply strips away successive direct sums of indecomposables with a common Harder--Narasimhan slope. Let $M_i$ denote the $i$-th semistable subquotient of the filtration satisfying $\mu_\lambda(M_i) = c_i$, for every $1 \leq i \leq r$. Define
\[
n_i :=\dim_\lambda(M_i) = \sum_{\beta:c_\beta=c_i} m_\beta a_\beta.
\]
Since every summand of $M_i$ has a common Harder--Narasimhan slope $c_i$, by definition, we have
\[
\begin{aligned}
\Theta_\lambda(M_i) = \sum_{\beta:c_\beta=c_i} m_\beta a_\beta c_\beta = n_i c_i.
\end{aligned}
\]
Set $D_k := \sum_{i=1}^k n_i$, with $D_0=0$.
By construction, the polygon associated to $M$ has as many edges as its indecomposable summands have distinct slopes. The $k$-th vertex of $P(M)$ is thus given by
\begin{equation}\label{eqn:abbrevVertex}
P(M)_k = \left(D_k, \sum_{i =1}^k n_i c_i\right) .
\end{equation} 
The vertex $P(M)_{k+1}$ may then be produced inductively by the addition of the term $(n_{k+1}, n_{k+1}c_{k+1})$ to the $k$-th vertex. The slope of the edge $P(M)_k \to P(M)_{k+1}$ is thus
\begin{equation}\label{eqn:slope}
\frac{\sum_{i=1}^{k+1} n_i c_i - \sum_{i=1}^k n_i c_i}{D_{k+1}-D_k} = \frac{n_{k+1}c_{k+1}}{n_{k+1}} = c_{k+1} = \mu_\lambda(M_{k+1}).
\end{equation}
For our choice of linear operator $\Theta_\lambda$, the Harder--Narasimhan filtration of any $Q$ representation $M$ will always produce a polygon of constant slope between consecutive nodes. In particular, the resulting graph in $\RR^2$ is a piecewise linear function defined on the interval $[0,\dim_\lambda(M)]$. In fact, note that every representation of $Q$ with common dimension vector $d_\lambda$ will have Harder--Narasimhan polygon defined on the common interval $[0,\dim_\lambda(d_\lambda)]$, since $\dim_\lambda$ recovers the total dimension of the representation. For any point $t$ appearing on this interval, let $h_M(t)$ denote the height of the polygon at that point, \emph{i.e.}, $(t, h_M(t))$ denotes the unique point on $P(M)$ with first coordinate $t$.
\begin{proposition}\label{prop:HN-height}
   Let $M$ be a finite-dimensional representation of $Q$ with dimension vector $d_M$, and take any $t \in [0,\dim_\lambda(d_M)]$. Then the point on $P(M)$ with first coordinate $t$ has second coordinate which may be expressed as
\[
h_M(t) =  \sum_{i =1}^{k-1} n_i c_i +
\left( t-D_{k-1}\right)c_k; \quad t\in [D_{k-1}, D_k],
\]
using the identity $D_k = \sum_{i=1}^k \dim_{\lambda} (M_i)$.
\end{proposition}

\begin{proof}
This is simply the formula for the line segment between two points. Indeed, the $k$-th edge of $P(M)$ has source given by the $(k-1)$-th vertex and target given by the $k$-th vertex, \emph{i.e.}, this edge may be described as follows:
\[
P_{k-1} = \left( D_{k-1}, \sum_{i =1}^{k-1}n_i c_i \right) \longrightarrow \left( D_k, \sum_{i =1}^{k}n_i c_i \right) = P_k
\]
Given the calculation performed in Equation~\ref{eqn:slope}, the Harder--Narasimhan slope of the $k$-th edge is literally the slope of this edge as it appears in the polygon: 
\[
c_k = \frac{n_k c_k}{n_k} =\frac{\Theta_\lambda(M_k)}{\dim_\lambda(M_k)} = \mu_\lambda(M_k).
\]
Therefore, using $P_{k-1}$ as our point of origin, we use the point-slope equation for the line segment
\[
\left( h_M(t) - \sum_{i =1}^{k-1}n_i c_i \right)= 
\left( t-D_{k-1} \right) c_k; \quad t\in [D_{k-1}, D_k],
\]
which may be rearranged to obtain the desired formula for $h_M(t)$, as required.
\end{proof}

\begin{corollary}\label{cor:HN-order-reduction}
Let $M,M'\in\operatorname{Rep}(Q,d)$ with
\[
h_M,h_{M'}:[0,\dim_\lambda(d)]\longrightarrow\mathbb R
\]
the height functions of their associated Harder--Narasimhan polygons. Then
\[
M\leq_{\mathrm{HN}}M'
 \quad \Longleftrightarrow\quad 
h_M(k)\leq h_{M'}(k)
\]
for every integer $k=0,1,\ldots,\dim_\lambda(d)$.
\end{corollary}

\begin{proof}
The forward direction follows by definition, so we assume that the inequality
\[
h_M(k)\leq h_{M'}(k)
\]
holds for every integer $0\leq k\leq \dim_\lambda(d)$. Since the first coordinate of every
vertex of either polygon is integral, both height functions are linear on
each interval $[k,k+1]$. The inequality at the endpoints therefore implies
the inequality throughout each such interval. This is to say that $P(M)$ lies on or below
$P(M')$, so $M\leq_{\mathrm{HN}}M'$.
\end{proof}
Of course, we are interested in type $A$ quiver varieties as a model to study the combinatorial aspects of Langlands parameters. As such, we pick up the discussion from Section~\ref{sec:quiverVarieties}: let $\lambda \in \Lambda(G)$ be an unramified parameter with transfer $\lambda^+$ and let $Q$ and $d_\lambda$ be the associated quiver and dimension vector given by the construction above, so that
\[
V_{\lambda^+} \cong \Rep(Q, d_\lambda).
\]
While the $H_\lambda$-orbits in $V_\lambda$
collect the equivalence classes of Langlands parameters attached to $\lambda$,
the $H_{\lambda^+}$-orbits in
$V_{\lambda^+}$ correspond to isomorphism
classes of representations of $Q$ with
dimension vector $d_\lambda$.
\begin{definition}
If $C_\phi \subset V_{\lambda}$ denotes the $H_\lambda$-orbit associated with the Langlands parameter $\phi \in \Phi(G)$, choose once an for all a representative 
\[
M_\phi \in C_{\phi} \subset \Rep(Q,d_\lambda)
\]
whose corresponding $H_{\lambda^+}$-orbit in $V_{\lambda^+}$ contains the image
of $C_\phi$ under the embedding
$V_\lambda\hookrightarrow V_{\lambda^+}$, \emph{i.e.}, a point on the natural $H_{\lambda^+}$-saturation of $C_\phi$ under the embedding. As above, we denote the associated Harder--Narasimhan polygon by $P(M_\phi)$.  
\end{definition}
Note that $P(M_\phi) = P(M_{\phi'})$ whenever $M_{\phi} \cong M_{\phi'}$, even though it may not necessarily be the case that $C_\phi = C_{\phi'}$ as $H_\lambda$-orbits in $V_\lambda$. This is due to the fact that one $H_{\lambda^+}$-orbit may restrict to the disjoint union of finitely-many $H_{\lambda}$-orbits under the embedding $V_{\lambda} \hookrightarrow V_{\lambda^+}$ (\emph{c.f.}, \cite{CHLLRXS26}*{Equation~15.8} for details). 

\begin{example}
Consider the Langlands parameters
$\phi_A, \phi_B \in \Phi(G)$  from Example~\ref{example:1}, where $G = U_8(E/F)$ and we saw that $\phi_A \leq_{\mathrm{LE}} \phi_B$. These parameters share a common infinitesimal parameter, whose exponent values at Frobenius produce the associated quiver
\[
Q:\quad
(-3/2) \longrightarrow (-1/2) \longrightarrow (1/2) \longrightarrow (3/2), \qquad d_\lambda = (1,3,3,1)
\]
The associated representations of $Q$, presented in such a way as to collect interval indecomposable representation whose interval shares a common centre, and placed in descending order according to the value of that common centre, is as follows:
\begin{align*}
M_{\phi_A}
&= I\left[\frac12,\frac12\right]
\oplus
\left(
 I\left[-\frac12,\frac12\right]
 \oplus
 I\left[-\frac32,\frac32\right]
\right)
\oplus
I\left[-\frac12,-\frac12\right],\\[6pt]
M_{\phi_B}
&= I\left[-\frac12,\frac32\right]
\oplus
I\left[-\frac12,\frac12\right]
\oplus
I\left[-\frac32,\frac12\right].
\end{align*}
The special case of the polygon described in Definition~\ref{def:polygon} attached to the linear form $\Theta_\lambda$ from Equation~\ref{eqn:linearFormLambda}. In particular, the first coordinate of each vertex is the sum of the
dimensions of the indecomposable interval summands whose centres are greater than or equal to the corresponding HN slope, while the second coordinate is the sum of their dimensions weighted by their respective centres. Calculating these values for $M_{\phi_A}$ and $M_{\phi_B}$ gives the following plot of the associated polygons:

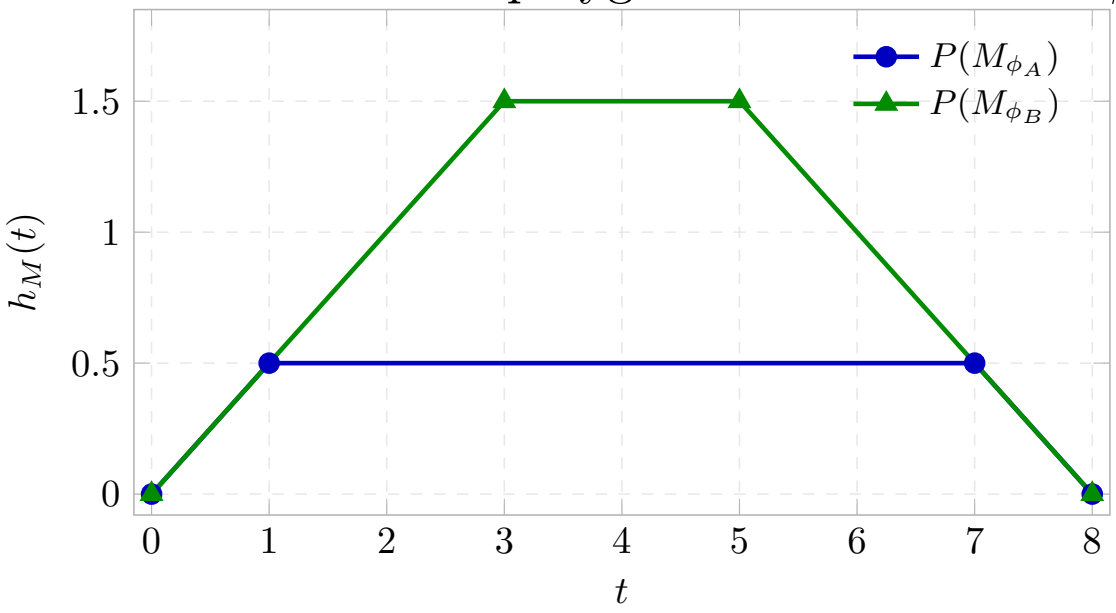
\begin{figure}[ht]
\caption{Harder--Narasimhan polygons associated
with $\phi_A$ and $\phi_B$.}
\label{fig:HN-polygons}
\centering
 \resizebox{0.5\linewidth}{!}{%
\begin{tikzpicture}
\begin{axis}[
    width=10.5cm,
    height=6.2cm,
    xmin=-0.15, xmax=8.15,
    ymin=-0.08, ymax=1.85,
    xtick={0,1,2,3,4,5,6,7,8},
    ytick={0,0.5,1,1.5},
    xlabel={$t$},
    ylabel={$h_M(t)$},
    grid=major,
    grid style={gray!18,dashed},
    axis line style={gray!60},
    tick style={gray!60},
    legend pos=north east,
    legend style={
        draw=none,
        fill=none,
        font=\small
    }
]
\addplot[
    blue!75!black,
    very thick,
    mark=*,
    mark size=2.2pt
] coordinates {
    (0,0)
    (1,0.5)
    (7,0.5)
    (8,0)
};
\addlegendentry{$P(M_{\phi_A})$}

\addplot[
    green!55!black,
    very thick,
    mark=triangle*,
    mark size=2.4pt
] coordinates {
    (0,0)
    (3,1.5)
    (5,1.5)
    (8,0)
};
\addlegendentry{$P(M_{\phi_B})$}
\end{axis}
\end{tikzpicture}
}
\end{figure}

Note that in this plot, the polygons overlap on the bookending intervals $[0,1]$ and $[7,8]$. By inspection,  $M_{\phi_A} \leq_{\mathrm{HN}} M_{\phi_B}$ and thus coincides with the comparison $\phi_A \leq_{\mathrm{LE}} \phi_B$. In the proceeding section, we will see that this coincidence is a general phenomenon. 
\end{example}

% We end this section by an immediate corollary of Lemma~\ref{lem:stableModules}, which characterizes the stable modules for this choice of Harder-Narasimhan filtraion with essentially tempered representations.

\section{Comparison of Polygons and Langlands Exponents}
We are now ready to compare the two main combinatorial objects attached to a Langlands parameter $\phi \in \Phi_\lambda(G)$, being the Langlands exponent list $L_\phi$ and the Harder--Narasimhan polygon $P(M_\phi)$ of the associated quiver representation $M_\phi$.
\index{$M_\phi$, quiver representation determined by the L-parameter $\phi$}
The result of this comparison will culminate in our first main result, stated at the end of this section. To this end, we demonstrate that the points of the positive-slope portion of $P(M_\phi)$ with integral first coordinates have second coordinates equal to the corresponding partial sums of $L_\phi$. Once again, we assume that the fixed infinitesimal parameter $\lambda$ is unramified for the duration of this section.
% , although at the end of the section, we will describe how to modify the stability characters in order to define a Harder--Narasimhan filtration that recovers the Langlands exponent list for Langlands parameters attached to an arbitrary (\emph{i.e.}, not necessarily unramified) infinitesimal parameter.

Such a precise relationship between $\mu_\lambda$-stability and the Langlands exponent list is intentional: taking the corresponding decomposition of $\phi$ and its associated quiver representation $M_\phi$
\[
\phi = \bigoplus_\beta
m_\beta\left(\phi_{\rho_\beta}\abs{\cdot}^{c_\beta}
\boxtimes [a_\beta]\right),
\qquad
M_\phi = \bigoplus_\beta
I[p_\beta,q_\beta]^{\oplus m_\beta},
\]
each indecomposable interval representation $I[p_\beta, q_\beta]$ appearing in the latter direct sum corresponds to a summand of $\phi$ with Langlands exponent $c_\beta = (p_\beta + q_\beta)/2$, and $c_\beta$ is precisely the Harder--Narasimhan slope of this interval indecomposable according to our choice of linear form $\Theta_\lambda$. Since both the Langlands exponent list (resp. Harder--Narasimhan filtration) are determined by ordering the common collection of Langlands exponents and Harder--Narasimhan slopes in descending order, the value 
\[
n_i:=
\sum_{\beta:c_\beta=c_i}
m_\beta(q_\beta-p_\beta+1),
\]
is at once the total dimension of the indecomposable summands of $M_\phi$ with $i$-th largest centre, as well as the multiplicity of the $i$-th largest exponent in the Langlands exponent list $L_\phi$, whenever $c_i >0$. 

\begin{proposition}\label{prop:HN-Langlands-poly}
Let $\phi \in \Phi(\GL_{N/E})$ be a Langlands parameter with unramified infinitesimal parameter $\lambda$ and let $C_\phi\subset V_{\lambda}$ be the corresponding orbit in its Vogan variety. Choose a representation $M_\phi\in C_\phi$ of $Q_{\lambda}$, and let $L_\phi$ be its Langlands exponent list. Then, 
\[
\sigma_k(L_\phi)=\max_{0\leq j \leq k}h_\phi(j)
\]
for every integer $k \in [0, \dim_\lambda M_\phi]$,  where $h_\phi$ is the height function associated to the Harder--Narasimhan polygon $P(M_\phi)$ from Proposition~\ref{prop:HN-height}, and $\sigma_k$ is the $k$-th partial sum of the Langlands exponent list $L_\phi$, as detailed in Definition~\ref{def:GG-order}. In particular, we obtain the following implication
\[
M_{\phi_1} \leq_{\mathrm{HN}} M_{\phi_2}
\quad \Longrightarrow \quad
\phi_1 \leq_{\mathrm{LE}} \phi_2,
\]
for any $\phi_1,\phi_2\in\Phi_\lambda(\GL_{N/E})$
\end{proposition}

\begin{proof} 
Let $\lambda$ be an unramified infinitesimal parameter and take any Langlands parameter $\phi \in \Phi_\lambda(\GL_{N/E})$. If $L_\phi$ is empty, then the result follows immediately, so assume the opposite, that $L_\phi$ is non-empty. Take $c_1 > \dots > c_r >0$ to be the positive Langlands exponents for $\phi$, so that $\phi$ has Langlands exponent list
\[
L_\phi = [c_1^{n_1} \, c_2^{n_2} \, \dots \, c_r^{n_r}]
\]
where $c_i^{n_i}$ means $c_i$ occurs consecutively in the list $n_i$-many times, in the usual way. By construction, the corresponding representation of $Q$ may thus be described as 
\[
M_\phi = \left( \bigoplus_{i = 1}^r M_i \right) \oplus M_0 \oplus M^-
\]
where $M_i$ is the direct sum of all indecomposable summands of $M_\phi$ determined by an interval of centre $c_i$, $M_0$ collects summands with interval centre $0$, and $M^-$ collects summands with negative interval centre. It is easy to see from the construction that $\dim_\lambda M_i = n_i$ for all $1 \leq i \leq r$. 
Then, for any integer $j \in [1,r]$, recall the identity 
\[
D_j = \sum_{i =1 }^j n_i = \sum_{i=1}^j \dim_{\lambda} (M_i),
\]
stated in Proposition~\ref{prop:HN-height}. Therefore, taking any integer $k \in [D_{j-1}, D_j]$, we have
\begin{align*}
\sigma_k(L_\phi) & = \sum_{i=1}^k L_\phi[i] \\
& = \left( \sum_{i=1}^{n_1} c_1  + \sum_{i=1}^{n_2} c_2 + \dots + \sum_{i=1}^{n_{j-1}} c_{j-1}  \right) + \left(k - D_{j-1}\right)c_j  \\
& = \sum_{i=1}^{j-1} n_i c_i + (k - D_{j-1}) c_j \\
& = h_\phi(k),
\end{align*}
where the last equality follows by the definition of the height function $h_\phi(k)$ from Proposition~\ref{prop:HN-height}.
Since $h_\phi$ is increasing on $[0,D_r]$ and non-increasing thereafter, we obtain
\[
\sigma_k(L_\phi)=\max_{0 \leq j \leq k}h_\phi(j),
\]
using the fact that $\sigma_k(L_\phi)$ is constant for $k\geq D_r$. In particular, if $M_{\phi_1}\leq_{\mathrm{HN}} M_{\phi_2}$, then
\[
\sigma_k(L_{\phi_1})
=\max_{0\leq j \leq k}h_{\phi_1}(j)
\leq \max_{0\leq j \leq k}h_{\phi_2}(j)
=\sigma_k(L_{\phi_2}),
\]
for every integer $k\in[0,\dim_\lambda M_{\phi_1}]$,
and the result follows. 
\end{proof}

\begin{lemma}\label{lem:HN-symmetry}
Let $\lambda$ be an unramified infinitesimal parameter and suppose $\phi, \phi'\in \Phi_\lambda(G)$.
Let $M_\phi$ and $M_{\phi'}$ be the associated representations in $V_{\lambda^+} \cong \Rep(Q_\lambda, d_\lambda)$. 
Then $P(M_\phi)$ and $P(M_{\phi'})$ are symmetric about the line $x = \dim_\lambda M_\phi /2$. Moreover, $M_{\phi} \leq_{\mathrm{HN}} M_{\phi'}$ if and only if
\[
h_\phi(k) \leq h_{\phi'}(k)
\]
for every integer $k \in [0, \dim_\lambda M_\phi/2]$.
\end{lemma}

\begin{proof}
By the symmetry of the positive and negative exponents of Langlands parameters for pure classical groups, described in Section~\ref{sec:GG-exponent-lists}, the slopes of their associated Harder--Narasimhan polygons occur in pairs of opposite sign, with equal multiplicity.
Since the slopes occur in opposite pairs with equal multiplicities, the total weighted slope is zero and the reflected segments have opposite slopes; hence $h_\phi(\dim_\lambda M_\phi-t)=h_\phi(t)$, with the analogous statement holding for $\phi'$. Thus both polygons are symmetric about the vertical line at $x=\dim_\lambda M_\phi/2$, and by Corollary~\ref{cor:HN-order-reduction}, it suffices to compare their heights at integer values on the first half of their common interval, \emph{i.e.} on the half interval $[0,\dim_\lambda(M_\phi)/2]$.
\end{proof}

\begin{theorem}\label{thm:GG-convexity}
Let $\lambda\in\Lambda(G)$ be an infinitesimal parameter with unramified transfer $\lambda^+$. $\lambda \in \Lambda(G)$ with endoscopic lift $\lambda^+$, let $\phi_1,\phi_2\in\Phi_\lambda(G)$ be as above and take $M_{\phi_1}, M_{\phi_2} \in \Rep(Q_\lambda, d_\lambda) \cong V_{\lambda^+}$ to be their associated quiver representations under the endoscopic embedding $V_\lambda \hookrightarrow V_{\lambda^+}$. Then,
\[
M_{\phi_1} \leq_{\mathrm{HN}} M_{\phi_2}
\qquad\Longleftrightarrow\qquad \phi_1\leq_{\mathrm{LE}}\phi_2.
\]
\end{theorem}
\begin{proof}
The forward implication follows from Proposition~\ref{prop:HN-Langlands-poly}. For the reverse implication, suppose that $\phi_1\leq_{\mathrm{LE}}\phi_2$, that is, there is an inequality of partial sums $\sigma_k(L_{\phi_1}) \leq \sigma_k(L_{\phi_2})$ for every $k$ in the domain, where $L_{\phi_1}$ and $L_{\phi_2}$ are the associated Langlands exponent lists. Using the symmetry of the polygons attached to $\phi_1$ and $\phi_2$ described in Lemma~\ref{lem:HN-symmetry}, the height functions $h_{\phi_1}$ and $h_{\phi_2}$ are non-decreasing on the first half of their common domain, on which all the polygon slopes, equivalently interval centres, are non-negative. Taking the transfer of these parameters, Proposition~\ref{prop:HN-Langlands-poly} identifies $\sigma_k(L_{\phi_i})$ with the maximum of $h_{\phi_i}(j)$ over all integers $0\leq j\leq k$. Since $h_{\phi_i}$ is non-decreasing on the first half of its domain, this maximum is attained at $j=k$, and thus
\[
h_{\phi_1}(k)=\sigma_k(L_{\phi_1})
\leq \sigma_k(L_{\phi_2})=h_{\phi_2}(k)
\]
for every integer $k\in[0,\dim_\lambda(d_\lambda)/2]$. The desired result that $M_{\phi_1} \leq_{\mathrm{HN}} M_{\phi_2}$ then follows immediately from Lemma~\ref{lem:HN-symmetry}. 
\end{proof}

\section{Convexity results through closure Order implications}

In this section we give a positive resolution to \cite{DEP25}*{Conjecture~6.3.4}.

\subsection{The order is compatible with folding and unramification}

It is well known that the closure order implies several of the usual orders on the set $\Phi_\lambda(G)$; however, the implication for the Langlands exponent preorder does not appear to be in the literature. In this section, we demonstrate this implication and use Theorem~\ref{theorem: OCC} to finalize the proof of \cite{DEP25}*{Conjecture~6.3.4} in the case of pure classical groups, which we state as Theorem~\ref{thm:closure-GG}. 

We begin with a geometric observation that holds true for arbitrary infinitesimal parameters, before returning to the unramified setting upon the proof of this observation.
\begin{lemma}\label{lem:closureComparison}
Consider the Vogan variety $V_\lambda = V_{\lambda^+}^{s}$
with acting algebraic group
$H_\lambda \subseteq H_{\lambda^+}$.
For $\phi_1,\phi_2\in\Phi_\lambda(G)$, the inclusion $C_{\phi_1^{+}}
\subseteq \overline{C}_{\phi_2^{+}}$ holds whenever $C_{\phi_1} \subseteq \overline{C}_{\phi_2}$, giving the implication
\[
\phi_1 \leq_{\mathrm{ZC}} \phi_2 \qquad \Longrightarrow \qquad \phi_1^{+}
\leq_{\mathrm{ZC}}\phi_2^{+}.
\]
Here the closures are taken in their respective
Vogan varieties, and $\phi_1^{+}$ denotes the image of $\phi_1$ under $\Phi_\lambda(G) \to \Phi_{\lambda^+}(\GL_{N/E}).$ 
\end{lemma}

\begin{proof}
By construction, $H_\lambda\subseteq H_{\lambda^+}$. As such,
every $H_\lambda$-orbit is contained in its
corresponding ambient $H_{\lambda^+}$-orbit, and thus
\[
C_{\phi_1}\subseteq\overline{C}_{\phi_2}
\subseteq\overline{C}_{\phi_2^{+}},
\]
where the last closure is taken in
$V_{\lambda^+}$.
Since this closure is
$H_{\lambda^+}$-invariant,
it contains the entire ambient orbit
$C_{\phi_1^{+}}$, as required.
\end{proof}
Following \cite{Rei03}*{Definition~3.3}, the Harder--Narasimhan in fact defines a stratification on its quiver variety. For $V_\lambda \cong \Rep(Q_\lambda,d_\lambda)$, define $R_d^{\mathrm{HN}}(d^*)$ to be the subset of this variety consisting of those representations of $Q$ with Harder--Narasimhan type $d^*$. By \cite{Rei03}*{Proposition~3.4}, these subsets stratify the quiver variety into irreducible, locally closed subvarieties.
\begin{proposition}\label{prop:closure-HN}
Let $\lambda$ be an unramified infinitesimal parameter for a general linear group over a non-Archimedean field. For any pair of Langlands parameters $\phi_1$ and $\phi_2$ associated with $\lambda$, take
$M_{\phi_1},M_{\phi_2}\in V_\lambda=\Rep(Q_\lambda,d_\lambda)$
to be the associated representations viewed as points in the type $A$ quiver variety. Then,
\[
\phi_1 \leq_{\mathrm{ZC}} \phi_2
\quad\Longrightarrow\quad
M_{\phi_2} \leq_{\mathrm{HN}}M_{\phi_1}.
\]
\end{proposition}

\begin{proof}
Denote by $d_{M_{\phi_2}}^*$ the Harder--Narasimhan type of $M_{\phi_2}$. Since $H_\lambda$-orbits in $V_\lambda$ correspond to isomorphism classes of representations of $Q$, the Harder--Narasimhan type
is constant on any such $H_\lambda$-orbit. This implies
\[
C_{\phi_2}\subseteq R_{d_\lambda}^{\mathrm{HN}}(d_{M_{\phi_2}}^*),
\]
where $R_{d_\lambda}^{\mathrm{HN}}(d_{M_{\phi_2}}^*)$
denotes the corresponding Harder--Narasimhan stratum.
Consequently,
\[
C_{\phi_1}\subseteq\overline{C}_{\phi_2}
\subseteq
\overline{R_{d_\lambda}^{\mathrm{HN}}(d_{M_{\phi_2}}^*)}.
\]
By \cite{Rei03}*{Proposition~3.7}, every representation in the closure of a Harder--Narasimhan stratum has a polygon lying on or above that of the original stratum. Thus, $P(M_{\phi_2})$ lies on or below $P(M_{\phi_1})$, and hence $M_{\phi_2}\leq_{\mathrm{HN}}M_{\phi_1}$.
\end{proof}

\begin{theorem}\label{thm:closure-GG}
Let $G$ be a pure classical group over a non-Archimedean
local field $F$ and let
$\lambda\in\Lambda(G)$ be an infinitesimal parameter for this choice. Then, for any relevant Arthur parameter $\psi \in \Psi_\lambda(G)$, 
\[
\phi_\pi \leq_{\mathrm{LE}} \phi_\psi   
\]
where $\phi_\pi \in \Phi_\lambda(G)$ is the corresponding Langlands parameter to any choice of representation $\pi \in \Pi_\psi(G)$, and $\phi_\psi$ is the unique Langlands parameter satisfying $\phi_\psi(w,x) = \psi(w,x,d_w)$, where $d_w = \diag(\abs{w}^{1/2}, \abs{w}^{-1/2})$. 
\end{theorem}
\begin{proof}
Let $\lambda\in\Lambda(G)$ be an arbitrary infinitesimal
parameter and take $\pi\in\Pi_\psi(G,F)$. Identify the transfers $\phi_\psi \mapsto \phi_\psi^{+}$ and
$\phi_\pi \mapsto \phi_\pi^{+}$, and write these parameters according to the ususal decomposition governed by cuspidal support
\[
\phi_\psi^{+}
=\bigoplus_\rho\phi_{\psi,\rho},
\qquad
\phi_\pi^{+}
=\bigoplus_\rho\phi_{\pi,\rho}.
\]
where $\rho$ ranges over the distinct irreducible unitary representations of $W_E$ occuring, up to unramififed twist, in the decomposition of
$\lambda \mapsto \lambda^+$, parameter for the general linear group of $G$ identified through the same endoscopic transfer. Each summand may be further decomposed as
\[
\phi_{\psi,\rho}
=\bigoplus_i\phi_\rho\abs{\cdot}^{c_{i,\rho}}
\boxtimes[a_{i,\rho}],
\qquad
\phi_{\pi,\rho}
=\bigoplus_j\phi_\rho\abs{\cdot}^{b_{j,\rho}}
\boxtimes[d_{j,\rho}],
\]
The argument proceeds according to a series of implications obtained throughout the body of this paper. We will state each implication explicitly. According to Theorem~\ref{theorem: OCC}, we have $\phi_\psi\leq_{\mathrm{ZC}}\phi_\pi$, and so 
\[
\phi_\psi\leq_{\mathrm{ZC}}\phi_\pi
\quad\Longrightarrow\quad
\phi_\psi^{+}
\leq_{\mathrm{ZC}}\phi_\pi^{+},
\]
follows, using Lemma~\ref{lem:closureComparison}. From \cite{Bal26}*{Section~3.5}, the decomposition
of $\lambda^+$ according to its cuspidal support
induces an equivariant decomposition of Vogan varieties
\[
V_{\lambda^+}\cong\prod_\rho V_{\lambda_\rho},
\qquad
H_{\lambda^+}\cong\prod_\rho H_{\lambda_\rho},
\]
where $\lambda_\rho$ denotes the infinitesimal parameter associated with the corresponding cuspidal factor. Since taking Zariski closures commutes with finite products, we obtain the implication. 
\[
\phi_\psi^{+}
\leq_{\mathrm{ZC}}\phi_\pi^{+}
\quad\Longrightarrow\quad
\phi_{\psi,\rho}\leq_{\mathrm{ZC}}\phi_{\pi,\rho}
\]
for every choice of $\rho$ in the indexing set defining the decomposition. Then
\[
\phi_{\psi,\rho}\leq_{\mathrm{ZC}}\phi_{\pi,\rho}
\quad\Longrightarrow\quad
\phi_{\psi,\rho}^{\ur}
\leq_{\mathrm{ZC}}\phi_{\pi,\rho}^{\ur},
\]
by the unramification procedure described in
Section~\ref{ssec:unramification}, since unramification does not affect the geometric structure of the Vogan variety for general linear groups,
from \cite{CR1}*{Section~6}. Proposition~\ref{prop:closure-HN} then provides 
\[
\phi_{\psi,\rho}^{\ur}
\leq_{\mathrm{ZC}}\phi_{\pi,\rho}^{\ur}
\quad\Longrightarrow\quad
M_{\phi_{\pi,\rho}^{\ur}}
\leq_{\mathrm{HN}}M_{\phi_{\psi,\rho}^{\ur}}.
\]
It follows from the comparison of Harder--Narasimhan and Langlands exponent preorders for unramified Langlands parameters of general linear groups described by Proposition~\ref{prop:HN-Langlands-poly} that
\[
M_{\phi_{\pi,\rho}^{\ur}}
\leq_{\mathrm{HN}}M_{\phi_{\psi,\rho}^{\ur}}
\quad\Longrightarrow\quad
\phi_{\pi,\rho}^{\ur}
\leq_{\mathrm{LE}} \phi_{\psi,\rho}^{\ur}.
\]
Furthermore, we saw in Lemma~\ref{lem:unramification} that if Langlands parameters that have been subjected to a process of unramification are ordered according to their exponents, then their original ramified counterparts are likewise ordered in the same way, giving
\[
\phi_{\pi,\rho}^{\ur}
\leq_{\mathrm{LE}}  \phi_{\psi,\rho}^{\ur}
\quad\Longrightarrow\quad
\phi_{\pi,\rho} \leq_{\mathrm{LE}}  \phi_{\psi,\rho},
\]
Since this must hold for every $\rho$ in the indexing set of the decompositon of the Langlands parameters, we get from Lemma~\ref{lem:concatenation} that it likewise holds globally for the transferred parameter:
\[
\phi_{\pi,\rho} \leq_{\mathrm{LE}}  \phi_{\psi,\rho}
\quad \Longrightarrow \quad 
\phi_{\pi}^{+} \leq_{\mathrm{LE}}  \phi_{\psi}^{+}
\]
Finally, it follows by definition that the Langlands exponent list for a Langlands parameter is identical to the Langlands exponent list for its transfer, since the decomposition of Langlands parameters providing their exponents only appears upon the realization of this transfer. As such, we get the concluding implication 
\[
\phi_{\pi}^{+} \leq_{\mathrm{LE}}  \phi_{\psi}^{+}
\quad\Longrightarrow\quad
\phi_\pi\leq_{\mathrm{LE}}\phi_\psi,
\]
providing the desired result.
\end{proof}

\subsection{Comparing some common partial orders}
\label{appendix:orders}

Aside from the closure order $\leq_{\mathrm{ZC}}$, \cite{HLLZ25} discuss three additional partial orders on the set of Arthur parameters of $\SO_{2n+1}$: the \emph{Deligne partition} partial order, the \emph{Arthur partition} partial order, and the \emph{operator} partial order, respectively denoted $\leq_{D}$, $\leq_{A}$, $\leq_{O}$. They write the closure relation with $\geq_C$; under our convention $C'\leq_{\mathrm{ZC}} C$ if and only if $C'\subseteq\overline{C}$, a relation $\psi_i\geq_C\psi_j$ in their notation is written $C_{\psi_j}\leq_{\mathrm{ZC}} C_{\psi_i}$ here. The Deligne partition and operator comparisons below are written in the parameter order displayed. 

\begin{proposition}\label{proposition: comparing orders}
The Langlands exponent preorder is does not coincide with any of the orders above: it is distinct from the Deligne parition order,the Arthur order, and the operator order. 
\end{proposition}

To see this, we adapt $\leq_{\mathrm{LE}}$ to the setting of special orthogonal groups and compare it to \cite{HLLZ25}*{Example~4.10} (though this distinction exists much more generally). Recall that an Arthur parameter of $\operatorname{SO}_{2n+1}(F)$ may be written in the form
\[
\psi = \bigoplus_{i=1}^r \rho_i \boxtimes [a_i] \boxtimes [b_i]
 \]
where, for every $1 \leq i \leq r$, $\rho_i$ denotes the underlying representation of $W_F$, and $[a_i]$ (resp. $[b_i]$) denotes the unique $a_i$-dimensional (resp. $b_i$-dimensional) irreducible representation of $\SL_2(\CC)$. Here we retain the source notation $b_i$ for the Arthur $\SL_2(\CC)$-dimension, denoted by $d_i$ in the main text.

In the case of \cite{HLLZ25}*{Example~4.10}, a common irreducible representation $\pi$ of $\SO_{9}(F)$ is identified that appears in the $A$-packet of four Arthur parameters:
\[
\Psi(\pi) = \{ \psi_1, \psi_2, \psi_3, \psi_4\},
\]
where
\begin{align*}
& \psi_1 = \left( \rho \boxtimes [2] \boxtimes [1] \right) \oplus \left( \rho \boxtimes [2] \boxtimes [1] \right)\oplus \left( \rho \boxtimes [4] \boxtimes [1]\right)  \\
& \psi_2 = \left( \rho \boxtimes [1] \boxtimes [2]\right) \oplus \left( \rho \boxtimes [2] \boxtimes [1]\right) \oplus \left( \rho \boxtimes [4] \boxtimes [1]\right) \\
& \psi_3  = \left( \rho \boxtimes [2] \boxtimes [1]\right) \oplus \left( \rho \boxtimes [3] \boxtimes [2]\right) \\
& \psi_4 = \left( \rho \boxtimes [1] \boxtimes [2]\right) \oplus \left( \rho \boxtimes [3] \boxtimes [2]\right)
\end{align*}
where $\rho$ is the trivial representation of $W_F$.
%Since all these parameters carry a common underlying representation of $W_F$, we can describe them using the abbreviation of notation
% \[
% \rho \boxtimes [a] \boxtimes [b] \sim [a.b],
% \]
% thus giving the associations
% \begin{align*}
% & \psi_1 \sim [2,1] + [2,1] + [4,1]
% && \psi_3 \sim [2,1] + [3,2]  \\
% & \psi_2  \sim [1,2] + [ 2,1] + [4,1]
% && \psi_4 \sim  [1,2] + [3,2]
% \end{align*}
The Deligne partition and operator orders coincide in this case, forming the diamond
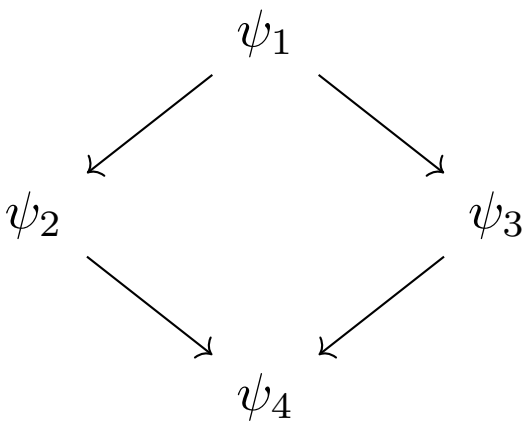
\[\begin{tikzcd}[ampersand replacement=\&]
	\& {\psi_1} \& \\
	{\psi_2} \&\& {\psi_3} \\
	\& {\psi_4}
	\arrow[from=1-2, to=2-1]
	\arrow[from=1-2, to=2-3]
	\arrow[from=2-1, to=3-2]
	\arrow[from=2-3, to=3-2]
\end{tikzcd}\]
Each downward arrow $\psi_i \to \psi_j$ indicates $\psi_i \leq_D \psi_j$ and $\psi_i \leq_O \psi_j$. Under our closure convention, these same edges read $C_{\psi_2}\leq_{\mathrm{ZC}} C_{\psi_1}$, $C_{\psi_3}\leq_{\mathrm{ZC}} C_{\psi_1}$, $C_{\psi_4}\leq_{\mathrm{ZC}} C_{\psi_2}$, and $C_{\psi_4}\leq_{\mathrm{ZC}} C_{\psi_3}$. 
 
\begin{lemma}
The Langlands Exponents order differs from the Deligne order and from the operator order.
\end{lemma}

\begin{proof}
The Langlands parameters $\psi_2$ and $\psi_3$ are incomparable under the closure, Deligne partition, and operator orders. The Arthur partition order is instead the total order
\[
\psi_1 \leq_{A} \psi_2 \leq_{A} \psi_3 \leq_{A} \psi_4.
\]

On the other hand, we can apply the preorder $\leq_{\mathrm{LE}}$ to the considered Arthur parameters: using the map $\psi \mapsto \phi_\psi$ we have
\begin{align*}
& \phi_{\psi_2} = \left( \rho |\cdot|^{1/2} \boxtimes [1]\right) \oplus \left( \rho|\cdot|^{-1/2} \boxtimes [1] \right) \oplus \left( \rho \boxtimes [2] \right) \oplus \left( \rho \boxtimes [4] \right) \\
&  \phi_{\psi_3} = \left( \rho\boxtimes [2] \right) \oplus \left( \rho |\cdot|^{1/2} \boxtimes [3] \right) \oplus \left( \rho |\cdot|^{-1/2} \boxtimes [3] \right)
\end{align*}
The four parameter lists are
\[
\begin{aligned}
L_{\psi_1} &= [0,0,0,0], &
L_{\psi_2} &= \left[ \frac{1}{2}, 0, 0, 0\right] , \\
L_{\psi_3} &= \left[ \frac{1}{2}, \frac{1}{2}, \frac{1}{2}, 0\right], &
L_{\psi_4} &= \left[ \frac{1}{2}, \frac{1}{2}, \frac{1}{2}, \frac{1}{2}\right].
\end{aligned}
\]
Considering the partial sums, we have
\begin{align*}
    & \sigma_1(L_{\psi_2}) = \frac{1}{2}  = \sigma_1(L_{\psi_3}) \\
    & \sigma_2(L_{\psi_2}) = \frac{1}{2} < 1 = \frac{1}{2} + \frac{1}{2} = \sigma_2(L_{\psi_3}) \\
    & \sigma_3(L_{\psi_2}) = \frac{1}{2} < \frac{3}{2} = \frac{1}{2} + \frac{1}{2} + \frac{1}{2} = \sigma_3(L_{\psi_3})\\
    & \sigma_4(L_{\psi_2}) = \frac{1}{2} < \frac{3}{2} = \frac{1}{2} + \frac{1}{2} + \frac{1}{2} + 0 = \sigma_4(L_{\psi_3})
\end{align*}
Thus, $\sigma_k(L_{\psi_2}) \leq \sigma_k(L_{\psi_3})$ for every $1 \leq k \leq 4$, with strict inequality already at $k = 2$. Together with $L_{\psi_1}=[0,0,0,0]$ and the fact that $L_{\psi_4}$ adds a final $\frac{1}{2}$ to $L_{\psi_3}$.
We plot their Harder--Narasimhan polygons in Figure~\ref{fig:Arthur-HN-polygons}.

\begin{figure}[ht]
\caption{Harder--Narasimhan polygons for $\psi_1,\psi_2,\psi_3,\psi_4$ and the dual Arthur parameters
$\widehat{\psi}_1,\widehat{\psi}_2,
\widehat{\psi}_3,\widehat{\psi}_4$.}
\label{fig:Arthur-HN-polygons}
\centering
 \resizebox{1.0\linewidth}{!}{%
\begin{tikzpicture}

\definecolor{polyblue}{RGB}{79,148,255}
\definecolor{polygreen}{RGB}{100,199,129}
\definecolor{polyorange}{RGB}{245,140,85}
\definecolor{polyyellow}{RGB}{250,207,77}

\begin{axis}[
    width=11cm,
    height=6cm,
    xmin=-0.15, xmax=8.15,
    ymin=-0.1, ymax=2.2,
    xtick={0,1,2,3,4,5,6,7,8},
    ytick={0,0.5,1,1.5,2},
    ymajorgrids=true,
    xmajorgrids=false,
    major grid style={gray!18, dashed},
    axis line style={draw=none},
    tick style={draw=none},
    legend style={
        at={(0.5,-0.15)},
        anchor=north,
        legend columns=4,
        draw=none,
        fill=none
    },
    legend image code/.code={
        \draw[only marks,mark=*,mark size=3pt]
        plot coordinates {(0cm,0cm)};
    }
]

\addplot[
    polyblue, thick,
    mark=*, mark size=2.5pt
] coordinates {
    (0,0) (1,0) (2,0) (3,0) (4,0)
    (5,0) (6,0) (7,0) (8,0)
};
\addlegendentry{$\psi_1$}

\addplot[
    polygreen, thick,
    mark=*, mark size=2.5pt
] coordinates {
    (0,0) (1,0.5) (2,0.5) (3,0.5)
    (4,0.5) (5,0.5) (6,0.5)
    (7,0.5) (8,0)
};
\addlegendentry{$\psi_2$}

\addplot[
    polyorange, thick,
    mark=*, mark size=2.5pt
] coordinates {
    (0,0) (1,0.5) (2,1) (3,1.5)
    (4,1.5) (5,1.5) (6,1)
    (7,0.5) (8,0)
};
\addlegendentry{$\psi_3$}

\addplot[
    polyyellow, thick,
    mark=*, mark size=2.5pt
] coordinates {
    (0,0) (1,0.5) (2,1) (3,1.5)
    (4,2) (5,1.5) (6,1)
    (7,0.5) (8,0)
};
\addlegendentry{$\psi_4$}
\end{axis}
\end{tikzpicture}
\qquad
\begin{tikzpicture}

\definecolor{polyblue}{RGB}{79,148,255}
\definecolor{polygreen}{RGB}{100,199,129}
\definecolor{polyorange}{RGB}{245,140,85}
\definecolor{polyyellow}{RGB}{250,207,77}

\begin{axis}[
    width=11cm,
    height=6cm,
    xmin=-0.15, xmax=8.15,
    ymin=-0.1, ymax=3.3,
    xtick={0,1,2,3,4,5,6,7,8},
    ytick={0,0.5,1,1.5,2,2.5,3},
    ymajorgrids=true,
    xmajorgrids=false,
    major grid style={gray!18,dashed},
    axis line style={draw=none},
    tick style={draw=none},
    legend style={
        at={(0.5,-0.15)},
        anchor=north,
        legend columns=4,
        draw=none,
        fill=none
    },
    legend image code/.code={
        \draw[only marks,mark=*,mark size=3pt]
        plot coordinates {(0cm,0cm)};
    }
]

\addplot[
    polyblue, thick, mark=*, mark size=3.5pt
] coordinates {
    (0,0) (1,1.5) (2,2) (3,2.5)
    (4,3) (5,2.5) (6,2) (7,1.5) (8,0)
};
\addlegendentry{$\widehat{\psi}_1$}

\addplot[
    polygreen, thick, mark=*, mark size=3pt
] coordinates {
    (0,0) (1,1.5) (2,2) (3,2.5)
    (4,2.5) (5,2.5) (6,2) (7,1.5) (8,0)
};
\addlegendentry{$\widehat{\psi}_2$}

\addplot[
    polyorange, thick, mark=*, mark size=2.5pt
] coordinates {
    (0,0) (1,1) (2,2) (3,2.5)
    (4,2.5) (5,2.5) (6,2) (7,1) (8,0)
};
\addlegendentry{$\widehat{\psi}_3$}

\addplot[
    polyyellow, thick, mark=*, mark size=2pt
] coordinates {
    (0,0) (1,1) (2,2) (3,2)
    (4,2) (5,2) (6,2) (7,1) (8,0)
};
\addlegendentry{$\widehat{\psi}_4$}

\end{axis}
\end{tikzpicture}
}
\end{figure}
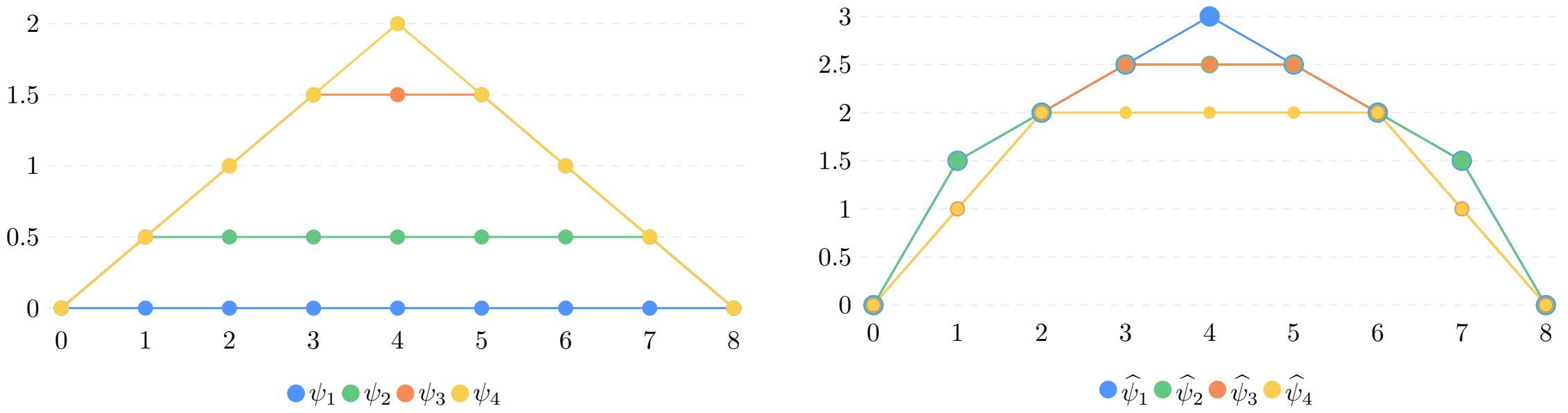

From direct verification of this plot
\[
\psi_1 \leq_{\mathrm{LE}} \psi_2 \leq_{\mathrm{LE}} \psi_3 \leq_{\mathrm{LE}} \psi_4.
\]
Thus, the Langlands Exponents preorder has $\psi_2 <_{\mathrm{LE}} \psi_3$, whereas the closure, Deligne partition, and operator orders leave them incomparable in this case. 
\end{proof}

\begin{lemma}
The Langlands Exponents order differs from the Arthur order.
\end{lemma}

\begin{proof}
To see that $\leq_{\mathrm{LE}}$ also differs from $\leq_{A}$, we consider the Aubert duals
\begin{align*}
& \widehat{\psi}_1
= \left( \rho \boxtimes [1] \boxtimes [2]\right)
\oplus \left( \rho \boxtimes [1] \boxtimes [2]\right)
\oplus \left( \rho \boxtimes [1] \boxtimes [4]\right) \\
& \widehat{\psi}_2
= \left( \rho \boxtimes [2] \boxtimes [1]\right)
\oplus \left( \rho \boxtimes [1] \boxtimes [2]\right)
\oplus \left( \rho \boxtimes [1] \boxtimes [4]\right) \\
& \widehat{\psi}_3
= \left( \rho \boxtimes [1] \boxtimes [2]\right)
\oplus \left( \rho \boxtimes [2] \boxtimes [3]\right) \\
& \widehat{\psi}_4
= \left( \rho \boxtimes [2] \boxtimes [1]\right)
\oplus \left( \rho \boxtimes [2] \boxtimes [3]\right).
\end{align*}
We remark that $\widehat{\psi}_2$ and $\widehat{\psi}_3$ are incomparable under the partial order $\leq_{A}$. Their parameter lists and partial sums are
\begin{align*}
& L_{\widehat{\psi}_1} = \left[\frac{3}{2},\frac{1}{2},\frac{1}{2},\frac{1}{2}\right],
&& (\sigma_k(L_{\widehat{\psi}_1}))_{k=1}^4 = \left(\frac{3}{2},2,\frac{5}{2},3\right), \\
& L_{\widehat{\psi}_2} = \left[\frac{3}{2},\frac{1}{2},\frac{1}{2},0\right],
&& (\sigma_k(L_{\widehat{\psi}_2}))_{k=1}^4 = \left(\frac{3}{2},2,\frac{5}{2},\frac{5}{2}\right), \\
& L_{\widehat{\psi}_3} = \left[1,1,\frac{1}{2},0\right],
&& (\sigma_k(L_{\widehat{\psi}_3}))_{k=1}^4 = \left(1,2,\frac{5}{2},\frac{5}{2}\right), \\
& L_{\widehat{\psi}_4} = [1,1,0,0],
&& (\sigma_k(L_{\widehat{\psi}_4}))_{k=1}^4 = (1,2,2,2).
\end{align*}
We also plot the resulting Harder--Narasimhan polygons in Figure~\ref{fig:Arthur-HN-polygons}, from which we read the following inequalities: 
\[
\widehat{\psi}_4 \leq_{\mathrm{LE}} \widehat{\psi}_3 \leq_{\mathrm{LE}} \widehat{\psi}_2 \leq_{\mathrm{LE}} \widehat{\psi}_1.
\]
In particular, $\widehat{\psi}_3 <_{\mathrm{LE}} \widehat{\psi}_2$ even though the same two parameters are incomparable under $\leq_{A}$, thus demonstrating that these orders differ.
\end{proof}

\section{Exact synthesis and Hermitian lattices}
\label{ssec:exactSynthesis}
 
We now turn to the second quantum computing problem. The golden gates story above concerns \emph{approximate} synthesis. 
Its complement is \emph{exact} synthesis: many important unitaries have matrix entries in an arithmetic ring such as $\ZZ[i, \tfrac{1}{\sqrt2}]$, and for these one asks for an exact gate decomposition --- typically minimizing the number of expensive non-Clifford gates, the so-called $T$-count. 
This theory needs no automorphic input at all; it is pure algebra over local rings. 
Kliuchnikov and Sch\"onnenbeck \cite{KS24synth} recently recast it in terms of Hermitian lattices over CM fields (a lattice here is a discrete grid of vectors inside a vector space, equipped with a Hermitian inner product). 
This produces the same combinatorics we have used here, as we now explain.

Fix a CM field $E$, its ring of integers $\mathcal{O}_E$, and a prime element $\xi$ generating a prime ideal $\mathfrak{p}$; the matrices of interest have entries with only powers of $\xi$ in the denominator. 
To a unitary $U$ they attach a vector of non-negative integers
\[
\vec\nu_B(U) = (k_1, \dots, k_N),
\qquad k_1 \geq \dots \geq k_N \geq 0,
\]
recording the $\mathfrak{p}$-adic sizes of the denominators of $U$ in a canonical form (technically: the valuations of its invariant factors in a distinguished basis;
\cite{KS24synth}*{Theorem~4.1}. 
This vector measures how far $U$ is from being implementable by cost-free Clifford gates, and for the standard gate sets it tracks the $T$-count. 
Their two structural results are: composing unitaries is subadditive,
\[
\vec\nu_B(UV) \;\preceq_w\; \vec\nu_B(U) + \vec\nu_B(V),
\]
in the \emph{weak majorization} order $\preceq_w$
\cite{KS24synth}*{Lemma~4.2}; and an \emph{intermediate lattice property} \cite{KS24synth}*{Theorem~7.3} from which they prove that a simple greedy search finds optimal-up-to-constants circuits for several two-qubit gate sets, in time proportional to the
$T$-count \cite{KS24synth}*{Theorem~4.4}.
 
Our central observation here is that each of these ingredients has a name in our setting. 
First, the order: weak majorization compares two non-increasing lists by their partial sums --- which is, word for word, the definition of our Langlands Exponents order. 
Second, the vector: their lattices are Hermitian with respect to a ramified quadratic extension of local fields, so the symmetry group acting on them is a ramified quasi-split unitary group --- the setting of Section~\ref{ssec:PU3ramified} --- and the network of lattices they navigate is the vertex set of
the Bruhat--Tits building of that group (a fact the authors note, citing \cite{AN02}). 
In building language, $\vec\nu_B(U)$ is the\ emph{relative position} of the two lattices $L$ and $UL$: the standard invariant recording how one grid sits inside another.
Third, the inequality: subadditivity of relative positions under composition is the classical convexity theorem for products (the $p$-adic analogue of the Horn eigenvalue inequalities). 
Fourth, the intermediate lattice property is the statement that any two vertices of the building lie in a common apartment, where relative positions add up coordinate-wise. 
And fifth, their search heuristics
\[
h_{\vec p}(U) = \sum_{k=1}^{N} p_k \sum_{j=1}^{k} \vec\nu_B(U)_j,
\qquad p_k > 0,
\]
are precisely the positive combinations of our partial-sum
functionals $\sigma_k$: the admissible heuristics for exact
synthesis are exactly the monotone functionals of our convexity order, and their greedy algorithm is strict descent along that order. 
In one sentence: the convexity order of this paper governs
both sides of the subject at once --- exponent lists of parameters on the number-theoretic side, denominator complexity of circuits on the algorithmic side.

This identification converts three of the open problems in
\cite{KS24synth}*{Section~8} into questions about our folded local structure:
\begin{enumerate}[label=(\roman*)]
\item \emph{Replacing enumeration by geometry.} Their efficiency theorem covers four gate sets; the harder cases are proved by having a computer enumerate lattices, and they explicitly ask whether the building structure can replace the enumeration. 
\item The vertex classification of Section~[REF] is precisely the combinatorial skeleton of the local structure around each vertex, and the property they verify case by case is a statement about $H_\lambda$-orbits there. A uniform proof through this structure would extend their theorem to gate sets whose enumerations are currently out of reach.
\item \emph{Classifying non-Clifford gates.} They observe
empirically that two-qubit unitaries with $\vec\nu_B(U) = (1,1)$ are exactly the Clifford-conjugates of $T \otimes I$, while $(2,0)$ captures $T \otimes T$ and the $CS$ gate. 
Note $(1,1) \preceq (2,0)$: the classification is by strata of the convexity order, and the refinement they ask for is the closure pattern of those strata --- which is what our rank-triangle combinatorics \cites{CR1,CR2} computes.
\end{enumerate}
 
%\section{Next steps}

We expect that Theorem~\ref{theorem: LEO} can be used to generalize some of the main results in \cite{DEP25} and will be used to produce new gate sets. We observe that our framework is not restricted to values of $n$ that are powers of $2$, and we expect that fact will provide extra flexibility for other models of quantum computation.

We conclude by indicating how the two synthesis theories fit together. Exact synthesis \cites{KS24synth,RS16} is navigation in the Bruhat--Tits building at a single prime: given one target, measure its distance from the origin and find a route. It is unconditional, and its complexity is governed by relative positions --- the local dominance combinatorics above. 
Approximate synthesis \cites{PS18,EP22,DEP25} asks a global, statistical question about the same walks: do the endpoints of all length-$\ell$ walks spread evenly over the compact group $PU(n)$? 
Evenness is governed by density statements. 
Both theories therefore rest on the same local geometry, read in two ways: orbit closures bound relative positions on the exact side, and orbit closures bound exponent lists of automorphic local factors on the approximate side. 
For the super-golden gate sets of \cites{PS18,DEP25}, the navigation algorithm approximates a target by solving a sequence of local problems on the building, with the cost of each step controlled by the same spectral data as the covering property. 
The building appearing there is obtained from the type $A$ building by folding along the unitary involution --- in direct parallel with our presentation $V_\lambda = V_{\lambda^+}^{s}$. 

%We expect a precise correspondence: that the strata of $V_\lambda$ index the possible local shapes encountered along a navigation path, with the closure order bounding how those shapes can degrade. 

\bibliographystyle{plain}
\bibliography{references}

%\printindex

\end{document}